\documentclass[12pt]{amsart}
 
\usepackage[a4paper,top=3.6cm,bottom=3.7cm,inner=2.3cm,outer=2.3cm]{geometry}
\usepackage {graphicx,graphics}
\usepackage{color,ifpdf}
\usepackage{amsmath,amssymb,amsfonts,dsfont,enumerate,url,mathrsfs}
\usepackage {hyperref,mathabx}
\usepackage{epsfig}

\usepackage{graphics,graphicx,psfrag}

\usepackage{graphicx,tikz}
\usetikzlibrary{decorations.pathreplacing} 
\usetikzlibrary{shapes.symbols}
 \usetikzlibrary{shapes.geometric}
 \usetikzlibrary{shapes.callouts}
\usetikzlibrary{calc}

\tikzset{
  ls base/.style={>=stealth,line cap=round,line join=round,
    every node/.style={font=\footnotesize,inner sep=1pt,text=black!85}},
  ls axis/.style={->,draw=black!72,line width=0.50pt},
  ls frame/.style={draw=black!55,line width=0.45pt},
  ls level/.style={draw=black!65,line width=0.50pt},
  ls dashed/.style={dash pattern=on 2.2pt off 1.6pt},
  ls guide/.style={ls dashed,draw=black!43,line width=0.38pt},
  ls graph/.style={draw=blue!75!black,line width=0.90pt},
  ls graph old/.style={draw=black!55,line width=0.76pt},
  ls graph next/.style={draw=purple,line width=0.85pt},
  ls spectrum/.style={draw=green!55!black,line width=0.90pt},
  ls comparison/.style={ls dashed,draw=red!75!black,line width=0.65pt},
  ls active/.style={draw=green!45!black,fill=green!10,line width=0.42pt},
  ls active outline/.style={draw=green!45!black,fill=green!8,line width=0.40pt},
  ls stopping/.style={draw=black!50,fill=gray!8,line width=0.42pt},
  ls gap/.style={draw=orange!75!black,fill=orange!15,line width=0.42pt},
  ls active indicator/.style={draw=green!55!black,line width=0.60pt},
  ls gap indicator/.style={draw=orange!75!black,line width=0.60pt},
  ls pointer/.style={->,draw=green!55!black,line width=0.50pt},
  ls measure/.style={<->,draw=red!75!black,line width=0.55pt},
  ls dimension/.style={<->,draw=black!65,line width=0.50pt},
  ls brace/.style={decorate,decoration={brace,amplitude=4pt},draw=black!65,line width=0.48pt},
  ls tick/.style={draw=black!60,line width=0.38pt},
  ls graph label/.style={text=blue!75!black},
  ls spectrum label/.style={text=green!55!black},
  ls active label/.style={text=green!45!black},
  ls gap label/.style={text=orange!75!black},
  ls measure label/.style={text=red!75!black}
}

 \numberwithin{equation}{section}
 
\newtheorem{theorem}{Theorem}[section]
\newtheorem{proposition}[theorem]{Proposition}

\newtheorem{remark}[theorem]{Remark}
\newtheorem{lemma}[theorem]{Lemma}
\newtheorem{definition}[theorem]{Definition}
\newtheorem{corollary}[theorem]{Corollary}

\newcommand\ep{{\varepsilon}}

\newcommand\zu{[0,1]}

\newcommand\mk{\medskip}
\newcommand\sk{\smallskip}

\newcommand{\R}{\mathbb{R}}
\newcommand{\N}{\mathbb{N}}

\newcommand\ds{\displaystyle}

\newcommand\graph{{\mbox{Graph}}}

\newcommand{\calR}{{\mathcal{R}}}

\AtEndDocument{%
}

\begin{document}
\title[Prescription of level sets]{Prescription of Hausdorff dimension of level sets\\ for H\"older continuous functions}

 \author{C\'eline ESSER}
 \author{St\'ephane Seuret}         

 \address{C\'eline Esser, D\'epartement de Math\'ematique, Universit\'e de Li\`ege, All\'ee de la d\'ecouverte 12, 4000 Li\`ege, Belgium}
\email{celine.esser@uliege.be}
 \address{St\'ephane Seuret,   Univ Paris Est Creteil, Univ Gustave Eiffel, CNRS, LAMA UMR8050, F-94010 Creteil, France}
\email{seuret@u-pec.fr}

 
%
%
\begin{abstract}
In this article, we study  the Hausdorff dimensions of the level sets of continuous functions and the distribution of these dimensions. We show that for $\alpha$-H\"older continuous
functions on $[0,1]^d$, restrictions on the Hausdorff dimension of the sets of levels whose corresponding level sets have a given dimension arise, which do not exist in the continuous setting.
We prove the optimality of these bounds by constructing suitable   self-affine-like functions.

We then address two closely related prescription problems: the prescription of the level-set profile and that of the associated dimension spectrum. We show that the critical value
$d-\alpha$ separates two regimes. In the subcritical range, arbitrary continuous level-set profiles taking values in $(d-1,d-\alpha)$ can be prescribed, while in the supercritical
range, we establish a prescription result  compact sets $K$ of levels under some assumptions on the Assouad dimensions of sets involving $K$ and the dimensions to be prescribed. For continuous functions, arbitrary continuous profiles and spectra can be realized within the natural dimensional ranges.

Finally, we point out consequences for the multifractal analysis of functions and stochastic processes.
\end{abstract}



\maketitle

\section{Introduction}

Level sets of continuous functions arise naturally in various mathematical fields, including geometric measure theory, probability theory, and the study of irregular functions. For  $d\geq 1$ an integer and a    function   $f:\zu^d\to\R$  and   $y\in\R$, we denote by
\begin{align*}
L_f(y)&=\{x\in\zu^d:f(x)=y\},
\end{align*}
the level set of $f$ at level $y$. The dimensional properties of such sets will be quantified using the Hausdorff and Assouad dimensions, respectively denoted by $\dim_H $ and $\dim_A$.

Their size and structure have been investigated from several viewpoints, and allow one to describe ``how much time" a function spends at a given level.  This question has been addressed for various classes of functions and stochastic processes. A classical example is the Brownian motion on $[0,+\infty)$, for which Perkins  \cite{Perkins}   proved that almost surely all level sets have Hausdorff dimension 1/2  - see also \cite{Geman-Horowitz} for a survey on this subject, explaining in particular why local times and   occupation measures provide a natural framework to describe the time spent by a process at a given level. Level sets of (discontinuous) Lévy and stable processes have also been the subject of intense research \cite{SXY,KX}.

The size of the level sets is clearly related to the study of the regularity of 
functions, since, at least intuitively, the lower the regularity of a function, the larger its level sets. In this article we will in particular investigate how the H\"older regularity of a function influences the size of its level sets, and build functions whose level set profile defined by
\begin{equation}
    \label{def-profile}
    y\in \R \longmapsto \dim_H L_f(y)
\end{equation}
is continuously prescribed. We will also focus on the constraints on such profiles, and obtain sharp results regarding their prescription for every  H\"older regularity.

A second, less immediate, link between level sets and regularity, and one of the motivations of this article,  is provided by multifractal analysis, which investigates the variation of the pointwise regularity exponents of a function.  Let us   explain this connection and  start by recalling how the pointwise behavior of a  function is quantified.

\begin{definition}
For $\alpha>0$, $x_0\in \R^d$, a locally bounded function  $g\in  L^\infty_{loc}(\R^d,\R)$ belongs to $C^\alpha(x_0)$ if and only if there exist a polynomial $P$ of degree at most $\lfloor \alpha\rfloor$ and   $C,\delta>0$ such~that
\begin{equation}
\label{def-pointwise}
\text{for every } x \text{ with } |x-x_0|\leq \delta,\qquad
|g(x)-P(x-x_0)| \leq C|x-x_0|^\alpha .
\end{equation}
The pointwise H\"older exponent of $g$ at $x_0$ is defined as
\[
H_g(x_0)= \sup \Big\{\alpha > 0: g\in C^\alpha(x_0) \Big\} \vee 0 \in [0,+\infty].
\]
\end{definition}

Rather than computing its pointwise H\"older exponent at each point, it is often more relevant to describe their range and distribution, through the multifractal spectrum.

\begin{definition}
The iso-H\"older sets of a function $g \in L^\infty_{loc}(\R^d, \R)$ are defined, for $H\geq 0$, by
\[
E_g(H) = \{x \in \R^d : H_g(x)=H\}.
\]
The multifractal spectrum $D_g$ of $g$ is the mapping (using the convention $\dim_H\emptyset=-\infty$)
\[
D_g: \, H \longmapsto \dim_HE_g(H).
\]
\end{definition}

The key remark is that  the multifractal spectrum of $g$ is nothing but  the   level set profile \eqref{def-profile} of  the mapping   $H_g:\R^d\to [0,+\infty]$. Thus,  describing the possible values of a multifractal spectrum is equivalent to describing the level set profile of a function. We focus on the  following question: can a function $g:\R^d\to\R$ with a continuous pointwise H\"older function  $H_g$ have a standard bell-shaped multifractal spectrum? This problem is particularly relevant for multifractional Brownian motions \cite{BJR97,PLV95}, which are known to have, almost surely, continuous sample paths with continuous exponents,  and are often used  to model  physical phenomena. As a consequence of our results, we will see that the answer is negative when the pointwise H\"older exponent function belongs to $C^\eta$ for some positive $\eta$.

\medskip

We now review   existing results on level sets of continuous functions.  Topological   properties  (perfectness, uncountability) of level sets of $C^n$, $C^{n,\alpha}$ (for $n\geq 1$, $0<\alpha<1$) and Lipschitz functions were characterized in~\cite{DD01,DAn02}. In contrast, we focus on the Hausdorff dimension of the level
sets of $\alpha$-H\"older functions. 
In ~\cite{Kir95}, Kirchheim described   the Hausdorff measure and dimension of level sets of Baire generic continuous mappings in Euclidean spaces. The Hausdorff dimension of level sets of generic continuous functions on compact and fractal sets were later studied by Balka, Buczolich and Elekes~\cite{BBE12}. The H\"older setting was then considered by Buczolich, Maga and V\'ert\'esy for  generic functions on fractal sets~\cite{BMV22}; see also the more recent investigations of box dimensions in~\cite{BM24,BM26}.  In ~\cite{KSC04},   Kirchheim and Serra Cassano built a $1/2$-H\"older function whose level sets have Hausdorff dimension at least $1/2$. Rajala later proved that, for every $0<\alpha\leq 1$, there exists an $\alpha$-H\"older function on $\R$ such that every level set has positive $(1-\alpha)$-dimensional Hausdorff measure~\cite{Raj26}. Thus the  exponent $1-\alpha$  appears to be critical for $\alpha$-H\"older functions, and may occur simultaneously for all levels.

In a different direction, Balka, Darji and Elekes studied level sets of prevalent continuous maps~\cite{BDE16}. For prevalent H\"older functions on the interval, Anttila, B\'ar\'any and K\"aenm\"aki proved that a set of levels of positive Lebesgue measure has corresponding level sets of Hausdorff dimension $1-\alpha$, and, when $0<\alpha<1/2$, that every level set has upper box dimension at most $1-\alpha$~\cite{ABK25}. Analogous results for prevalent Weierstrass functions were obtained by Buczolich, K\"aenm\"aki and Maga~\cite{BKM25}. These works concern the behavior of generic or prevalent functions rather than the prescription of the dimensions of   level sets.

A different, complementary, question is to understand the possible distributions of the dimensions of the level sets of a given function, and in particular to determine which distributions can be prescribed. Such questions    already appeared for special functions. For instance, Lagarias and Maddock~\cite{LM11} studied the level sets of the Takagi function and introduced a Hausdorff dimension spectrum which measures the size of the set of levels whose level sets have dimension at least a prescribed value - see also \cite{Allaart}.  In the framework of smooth functions, Armstrong and
O'Farrell~\cite{AO22} proved that, for $k\geq1$ an integer and $\beta\in(0,1)$, the sharp upper bound for the Hausdorff dimension of the set of levels whose corresponding level sets have Hausdorff dimension at least $\beta$ is $(1-\beta)/k$
among $C^k$ functions on an interval.

Our purpose   is to investigate these questions for $C^\alpha$   functions, for $\alpha\in [0,1)$. We first obtain a universal restriction on the distribution of large level sets (that depends on $\alpha$) and show that it is optimal. We then address two related prescription problems: the pointwise prescription of the dimensions of the level sets of a $C^\alpha$   function, and the prescription of the level-set dimension spectrum introduced below.

\begin{definition}
For $\beta\in[0,d]$, we  define the \emph{level-set dimension spectrum} and  \emph{upper level-set dimension spectrum} of $f$ by
\begin{eqnarray*}
S_f(\beta) = \dim_H Y_f(\beta) & \  \mbox{ where }  \hspace{3mm} 
Y_f(\beta)=\{y\in\R:\dim_H L_f(y)=\beta\},\\
S_f^{\geq}(\beta) =\dim_H Y_f^{\geq}(\beta) &  \  \mbox{ where } \hspace{3mm}  Y_f^{\geq}(\beta)=\{y\in\R:\dim_H L_f(y)\geq\beta\}.
\end{eqnarray*}
\end{definition} 

The spectrum $S_f$, which is the level set profile of the level set profile of $f$, records  the Hausdorff dimension of the set of levels whose associated level set has  dimension exactly $\beta$. Notice that the level sets spectrum considered by Lagarias and Maddock for the Takagi function~\cite{LM11} corresponds, with our terminology, to the upper spectrum $S_f^{\geq}$.

Fix $0<\alpha<1$ and assume that $f\in C^\alpha(\zu^d,\R)$, the set of $\alpha$-H\"older functions from $\zu^d $ to $\R$. 
Our first aim is to obtain universal upper bounds for  these spectra. A first bound is obtained as follows. The graph of $f\in C^\alpha(\zu^d,\R)$
\[
\graph_f=\{(x,f(x)):x\in\zu^d\}
\]
has upper box dimension at most $d+1-\alpha$. 
Using the classical Marstrand slicing theorem, one   deduces that, for every $\beta\in [0,d]$,
\begin{equation}
\label{maj1}
\dim_HY_f(\beta)\leq \min(1,d+1-\alpha- \beta).
\end{equation}
Indeed, by the generalized Marstrand slicing theorem (see, e.g., Theorem~3.3.1 in~\cite{BP17}; the same proof applies in $\R^{d+1}$), if $G\subset \R^{d+1}$ and there exists a set $A \subset \R$ such that
\[
\dim_H(G\cap  \{(x,y):x\in \R^d\}) \geq \beta
\quad \text{for every } y\in A,
\]
then $\dim_HG\geq \beta+\dim_HA$. Applying this result to $G=\graph_f$ and $A=Y_f^{\geq}(\beta)$, and using the fact that
\[
\dim_H(\graph_f \cap  \{(x,y):x\in \zu^d\}) = \dim_H L_f(y) \geq \beta
\quad \text{for every } y\in Y_f^{\geq}(\beta),
\]
we necessarily have $\dim_HY^\geq _f(\beta)+\beta\leq \dim_H\graph_f$. Since $\dim_H\graph_f \leq d+1-\alpha$, inequality \eqref{maj1} follows.

The first result of the paper improves this estimate by using the fact that we work with  graphs of  functions, rather than  arbitrary subsets of $\R^{d+1}$.  Its first item can also be derived
from the coarea inequality in a suitable metric (see Remark~\ref{rem-coarea}).

\begin{theorem}
\label{th-main1}
Let $0<\alpha<1$ and let $f\in C^\alpha(\zu^d,\R)$. Then
\begin{equation}
\label{upper-level}
S_f(\beta)\leq
\begin{cases}
\hspace{10mm} 0  & \mbox{ if } 0\leq \beta<d-1,\\ 
\displaystyle \min\Big(1,\frac{d-\beta}{\alpha}\Big) 
& \mbox{ if } d-1\leq \beta\leq d.
\end{cases}
\end{equation}
Moreover:
\begin{enumerate}
    \item 
for every $\beta\in[0,d]$, $
S_f^{\geq}(\beta)
\leq \min\Big(1,\frac{d-\beta}{\alpha}\Big).
$
\item If $d\geq2$ and $0\leq\beta<d-1$, then more precisely
$
Y_f(\beta)\subset\{\min f,\max f\}.
$
Consequently, there are at most two values $\beta\in[0,d-1)$ for which $Y_f(\beta)$ is non-empty.
\end{enumerate}
\end{theorem}

The results   in Theorem~\ref{th-main1} illustrate two different phenomena. The bound for the upper spectrum $S_f^{\geq}$ is non-trivial precisely when $\beta>d-\alpha$; in this range it is strictly sharper than \eqref{maj1} obtained from the  slicing argument above. When $d\geq2$, there is an additional restriction on $S_f$:   a non-extremal level set necessarily has Hausdorff dimension at least $d-1$ (Lemma \ref{lem-nonextremal-level}). Thus, for $\beta<d-1$, only the extremal values of the function can belong to $Y_f(\beta)$.

The improvement in the range $\beta>d-\alpha$ comes essentially from the single-valued structure of a graph: for each $x\in\zu^d$ there is exactly one $y$ such that $(x,y)\in\graph_f$. In particular, when the level sets have large Hausdorff dimension, only a small set of levels can support them. At the endpoint, Theorem~\ref{th-main1} implies, for instance, that
\[
\dim_H\{y:\dim_H L_f(y)=d\}\leq 0.
\]

\begin{figure}
\begin{tikzpicture}[ls base]


\begin{scope}[shift={(3,-5.8)}]

  \draw[ls axis] (0,0) -- (9,0) node[right] {$\beta$};
  \draw[ls axis] (0,0) -- (0,2.7)
    node[above] {$S_f(\beta)=\dim_HY_f(\beta) $};

  \draw[ls spectrum]
    (2.5,2.3) -- (4.2,2.3)    -- (6,0.);
\draw[ls spectrum]
 (0,0)-- (2.5, 0);
\draw[ls comparison] (4.2,2.3)  -- (8,0)  node[below]  {$d+1-\alpha$};

  \draw[ls guide] (4.2,0) -- (4.2,2.3);
 \node[left] at (-0.1,2.3) {$1$};
  \node[below] at (4.2,0) {$d-\alpha$};
  \node[below] at (6,0) {$d$};
    \node[below] at (2.5,0) {$d-1$};
 \draw[ls guide] (2.5,0) -- (2.5,2.3);
\node[ls spectrum label] at (2.5,2.3) {$\bullet$};
%

\end{scope}
 
\end{tikzpicture}
\caption{The upper bound in Theorem~\ref{th-main1} (in green) and the bound obtained from the dimension of the graph and slicing (dashed red line).}
\label{fig-2} 
\end{figure}
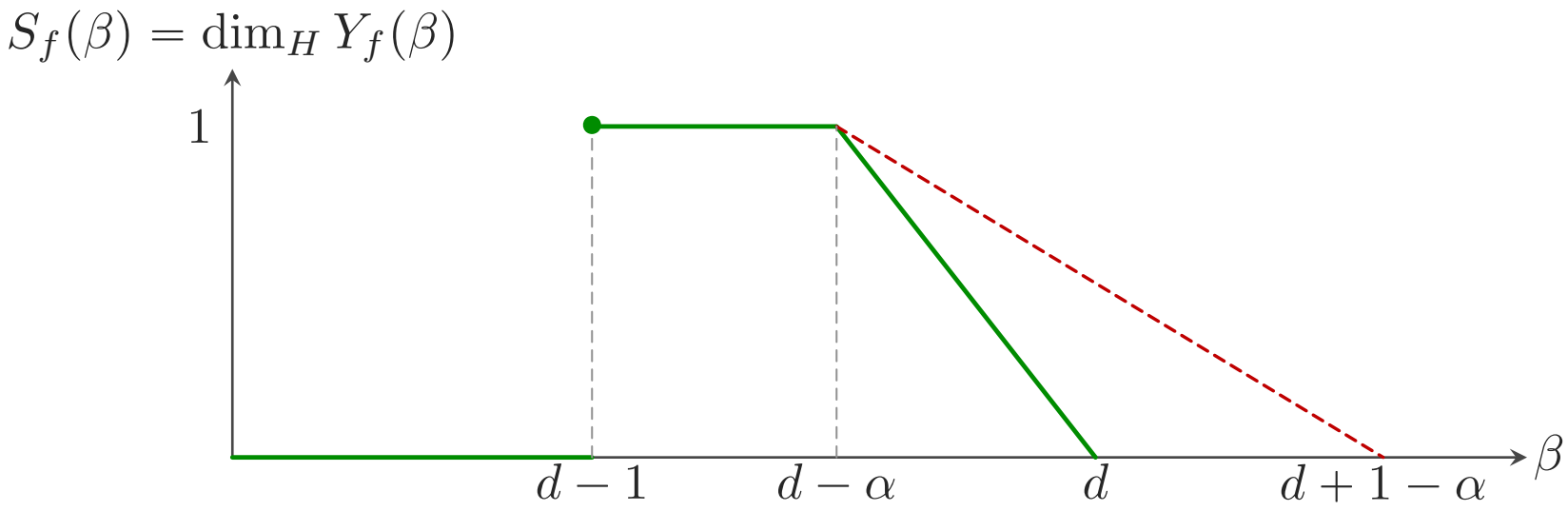

Our next result describes the optimality of the bounds  in Theorem~\ref{th-main1}. 

\begin{theorem}
\label{th-main2}
Let $0<\alpha<1$ and $d\geq1$.
\begin{enumerate}
\item If $0\leq\beta< d-1 $, there exists $f\in C^\alpha(\zu^d,\R)$ such that $Y_f(\beta)$ contains one point. 

\item If $d-1\leq\beta\leq d $,   then for every
 $
0\leq\delta\leq \min(1,\frac{d-\beta}{\alpha}),
 $ 
there exists $f\in C^\alpha(\zu^d,\R)$ such that
 $
S_f(\beta)=\delta.
 $
 
\end{enumerate}
In particular, the upper bounds for $S_f$ and $S_f^\geq$ in Theorem~\ref{th-main1} are optimal for every $\beta\in[0,d]$.
\end{theorem}

In dimension one, the optimality of the upper bound
in the range $0<\beta<1-\alpha$ follows from classical examples, see the beginning of Section \ref{sec-optimalite}. The main construction concerns the range $1-\alpha\leq\beta<1$ and consists in building an almost self-affine function. For $\beta=0$, we use a Cantor set
of injective levels, whose gaps are filled with functions having large level sets.
In higher dimensions, the range $\beta<d-1$ is realized
at an extremal level, while the range $\beta\geq d-1$
follows  essentially from the one-dimensional case by a simple product
construction.

\medskip

The second part of the paper concerns  two distinct, but closely related, prescription questions. The first one is the  prescription problem for the level set profile: given a continuous function $\Phi$, can one construct $f$ such that, for every $y$ in a prescribed set,
\[
\dim_H L_f(y)=\Phi(y) \ ?
\]
 The second one is a level-set dimension spectrum prescription problem: given a continuous function $\Psi$, can one impose, for a prescribed range of values of $\beta$, that 
\[
S_f(\beta)=\Psi(\beta) \ ?
\]

Theorem~\ref{th-main1} shows that these questions have two rather different regimes with a critical value   $d-\alpha$. Below this value, the upper bound for $S_f^{\geq}$ of Theorem~\ref{th-main1} is equal to $1$, hence it gives no non-trivial restriction on the size of the sets of levels. In this subcritical range $(d-1,d-\alpha)$, level-set dimensions can be prescribed continuously pointwise, away from the endpoints.

\begin{theorem}
\label{th-main3}
Let $0<\alpha<1$, $d\geq1$, and let $ \Phi:[0,1]\to(d-1,d-\alpha)$ 
be continuous. Then there exists $f\in C^\alpha(\zu^d,\zu)$ such that
\[
\text{for every }y\in\zu, \qquad \dim_H L_f(y)=\Phi(y).
\]
\end{theorem}

Above the threshold $d-\alpha$, a pointwise prescription on an interval of levels is impossible without further restrictions. For instance, if the profile is such that $\dim_H L_f(y)>d-\alpha+\ep$ on a non-empty open set of values of $y$, then  $S_f^\geq (d-\alpha+\ep)=1$,  contradicting Theorem~\ref{th-main1}. The appropriate substitute is a prescription on thinner sets of levels. The next result formulates a prescription result on smaller sets. The notion of Assouad dimension is key here, as detailed in Section \ref{sec-prescr-cantor}.

\begin{theorem}
\label{th-main-cantor}
Let $0<\alpha<1$, let $K\subset[0,1]$ be a non-empty compact
set with   $s=\dim_A K<1$, 
and let $\Phi:K\to[d-\alpha,d-
s \alpha]$ be continuous.
There exists $f\in C^\alpha([0,1]^d,[0,1])$ such that
\[
\mbox{for every }y\in K, \quad \dim_H L_f(y)=\Phi(y),
\]
while for every $y\in[0,1]\setminus K$, $L_f(y)$ is a finite union of hypercubes of dimension $d-1$.
\end{theorem}
 
  In fact, in Section~\ref{sec-prescr-cantor}, we prove a more general
prescription result in dimension $1$, see 
Theorem~\ref{th-cantor-renewal}, allowing profile with values in $ [1-\alpha, 1]$, in which the condition depends on
the Assouad dimensions of the sets
$K_{\Phi\geq\beta}=\{y\in K:\Phi(y)\geq\beta\}$.   


We can push further the study to treat the case where $f$ is assumed only continuous. In this case, there is no critical exponent and any continuous profile can be realized. 

\begin{theorem}\label{th-main-continuous}
Let $\Phi:[0,1] \to[d-1,d]$ 
be continuous. There exists a continuous function
$f:[0,1]^d\to[0,1]$, with $f(0,\cdots,0) = 0$ and $ f(1,\cdots,1) = 1$, such that for every $y\in[0,1]$,   $\dim_H L_f(y)=\Phi(y)$. 
\end{theorem}

Thus, for continuous functions, there is no restriction on a continuous level-set profile, and in particular the maximal value $d$ may be attained. The proof is given in Section~\ref{sec-continuous}.

\mk

We then turn to the prescription of $S_f$ itself.  We start with the continuous setting, where two successive applications of Theorem~\ref{th-main-continuous} allow us
to prescribe any continuous level-set dimension spectrum.

\begin{theorem}\label{th-main-continuous-prescription}
Let $d\geq1$ and let $\Psi:[d-1,d]\to[0,1]$ be continuous. There exists a continuous
function $f:[0,1]^d\to[0,1]$ such that $S_f=\Psi$ on $[d-1,d]$ and $Y_f(\beta)=\emptyset$
for every $\beta\in[0,d-1)$.
\end{theorem}

The pointwise and spectral prescription problems are linked
by a simple observation. Suppose that
Theorem~\ref{th-main-continuous} gives us a function $F$
satisfying
\[
\dim_H L_F(\beta)=\Psi(\beta).
\]
A second application of Theorem~\ref{th-main-continuous}
then yields a function $f$ whose level-set dimension
function $y\mapsto\dim_H L_f(y)$ is given by $F$.
Consequently,
\[
Y_f(\beta)=\{y:\dim_H L_f(y)=\beta\}
=\{y:F(y)=\beta\}=L_F(\beta),
\]
and hence
\[
S_f(\beta)=\dim_H L_F(\beta)=\Psi(\beta).
\]
This approach is developed in  Section \ref{sec-prescr-S_f}.

This mechanism can be adapted to the H\"older setting.
In the subcritical range $\beta\in[d-1,d-\alpha]$, where
the universal upper bound for $S_f$ is equal to $1$,
arbitrary continuous spectra can be realized on compact
subintervals of $(d-1,d-\alpha)$.

\begin{theorem}
\label{th-main-spectrum}
Let $0<\alpha<1$, let $d-1<a<b<d-\alpha$, and let $\Psi:[a,b]\to[0,1]$ be continuous. Then there exists $f\in C^\alpha(\zu^d,\zu)$ such that
$S_f=\Psi$ on $[a,b]$ and $Y_f(\beta)=\emptyset$ for every $\beta\notin[a,b]$.
\end{theorem}

Here, the second application of Theorem~\ref{th-main-continuous} is replaced by an application of Theorem~\ref{th-main3} (after suitable affine changes of variables).

A similar mechanism gives a   prescription result in the supercritical range $[d-\alpha,d]$. Here the level-set spectrum can no longer be chosen freely, as shown by \eqref{upper-level}. The requirement in Theorem~\ref{th-main-cantor} that the other level sets be of dimension $d-1$  is useful here, 
since it ensures that these levels do not contribute to the spectrum in the supercritical range.
The next result shows that continuous spectra can nevertheless be prescribed on an interval of large dimensions.

\begin{theorem}
\label{th-main-super-spectrum}
Let $0<\alpha<1$, let $\beta_0\in(d-\alpha,d)$, and let
$
\Psi:[d-\alpha,\beta_0]\to[0,(d-\beta_0)/\alpha]
$
be continuous.
There exists $f\in C^\alpha([0,1]^d,[0,1])$ such that $S_f=\Psi$ on $[d-\alpha, \beta_0]$. Moreover, $Y_f(\beta)=\emptyset$ for $\beta\notin\{d-1\}\cup[d-\alpha,\beta_0]$,
and $S_f(d-1)=1$.
\end{theorem}

  Together with Theorems~\ref{th-main1} and~\ref{th-main2}, these prescription results show the role of the threshold $d-\alpha$: below this value, the spectrum can be prescribed freely on compact subintervals of $(d-1,d-\alpha)$, whereas above it the admissible values are constrained by  the   bound $(d-\beta)/\alpha$.

\mk

Finally, as announced at the beginning of this introduction, we  present applications of the above results to the multifractal analysis of functions whose pointwise  H\"older exponent function is continuous.

\begin{corollary}
 \label{cor-main4}
Let $0< \alpha<1$ and let $g:\zu^d\to \R$ be a continuous function such that    $x\mapsto H_g(x)$ belongs to $C^\alpha(\zu^d)$.
Then, for every $d-\alpha <\beta\leq d$, 
\[
\dim_H\big\{H\geq 0: D_g(H)\geq \beta\big\}\leq \frac{d-\beta}{\alpha}.
\]
\end{corollary}


Due to the above remarks, this result follows directly from Theorem \ref{th-main1} applied to the function $H_g$, whose level set profile coincides with $D_g$.  Consequently, a function whose pointwise H\"older exponent
function is $C^\ep$-regular for some $\ep>0$ cannot have  a standard bell-shaped multifractal spectrum, i.e. a continuous concave spectrum with maximum equal to $d$.


\begin{corollary}
\label{cor-main5}
Under the assumptions of Corollary \ref{cor-main4}, if $D_g$ is continuous on a non-degenerate interval $I$, then $D_g(H)\leq d-\alpha$ for every $H \in I$. In particular,  for $\beta>d-\alpha$, the set $\{H:D_g(H)\geq \beta\}$ cannot contain an open set, and the multifractal spectrum $D_g$ cannot exhibit a standard continuous concave shape with maximum equal to $d$.
\end{corollary}

\begin{proof}
Assume that $D_g(H_0)>d-\alpha$ for some $H_0\in I$, and choose $\ep\in(0,\alpha)$ such
that $D_g(H_0)>d-\alpha+\ep$. By continuity of $D_g$ on $I$, and since $I$ is
non-degenerate, there exists a non-degenerate interval $J\subset I$ containing $H_0$
such that $D_g(H)>d-\alpha+\ep$ for every $H\in J$. Then
$J\subset\{H\geq0:D_g(H)\geq d-\alpha+\ep\}$, so this set has Hausdorff dimension $1$.
But $d-\alpha<d-\alpha+\ep<d$, and Corollary~\ref{cor-main4} gives
\[
\dim_H\{H\geq0:D_g(H)\geq d-\alpha+\ep\}\leq\frac{d-(d-\alpha+\ep)}{\alpha}=1-\frac{\ep}{\alpha}<1,
\]
a contradiction. The other two assertions follow directly: for $\beta>d-\alpha$,
Corollary~\ref{cor-main4} gives $\dim_H\{H:D_g(H)\geq\beta\}\leq(d-\beta)/\alpha<1$, so
this set contains no open interval; and a spectrum that is continuous on a
non-degenerate interval with maximum $d>d-\alpha$ is excluded by the first part.
\end{proof}

This obstruction is particularly relevant in the context of multifractional Brownian motions~\cite{PLV95,BJR97}, which are often used to model phenomena with time-varying regularity.  A natural question is whether these processes can model
phenomena whose theoretical or observed multifractal spectrum
is bell-shaped.
Under the standard assumption that  the Hurst function 
$H(\cdot)$ belongs to $C^\eta$ with $\eta>\sup_t H(t)$, the pointwise H\"older
exponent of a multifractional Brownian motion is almost surely equal to $H(t)$ at
every $t$, see \cite{AJT07}. Its multifractal spectrum is therefore  almost surely the level set profile of the deterministic function $H$. Corollary \ref{cor-main5} constitutes a theoretical obstruction to get continuous multifractal spectrum having values larger than $1-\eta$.  In particular, multifractional Brownian motions satisfying the above regularity assumption cannot model phenomena exhibiting
a standard bell-shaped multifractal spectrum with maximum equal to one.

Theorem~\ref{th-main-continuous} shows that this obstruction is due to   H\"older regularity of the exponent function. If the exponent function is only assumed to be continuous, arbitrary continuous multifractal spectra can be obtained, including spectra attaining the maximal value $1$.

\begin{corollary}\label{cor-main6}
Let $0<h_-<h_+<1$ and let
\[
D:[h_-,h_+]\to[0,1]
\]
be continuous. There exists a continuous function $g:[0,1]\to\mathbb R$ such that the pointwise H\"older exponent function $ x\longmapsto H_g(x) $ 
is continuous, has range $[h_-,h_+]$, and
\[
\mbox{for every }H\in[h_-,h_+], \quad D_g(H)=D(H)
.
\]
Moreover, $E_g(H)=\emptyset$ for $H\notin[h_-,h_+]$.
\end{corollary}

In particular, if $\max D=1$,  Corollary~\ref{cor-main5} implies that the pointwise H\"older exponent function of any function $g$ satisfying the conclusion of Corollary~\ref{cor-main6} cannot be H\"older continuous of any positive order.

In dimension one, Theorem~\ref{th-main-continuous} provides a continuous function $f$ with prescribed dimensions of all its level sets, including dimensions $0$ and $1$. Combining this with  the wavelet-based construction of functions with prescribed pointwise H\"older exponent functions due to Daoudi, L\'evy V\'ehel and Meyer~\cite{DLM98}, we will be able to construct a function satisfying the conditions of Corollary \ref{cor-main6}. Let us mention that Jaffard~\cite{Jaf92} constructed   continuous functions $f$ with prescribed multifractal spectrum having a quite general shape, including continuous ones. However, in Jaffard's   construction, the map $x \mapsto H_f(x)$ is not continuous; the additional feature of our result  is that the exponent function itself is continuous. Hence Corollaries~\ref{cor-main5} and~\ref{cor-main6} exhibit a sharp contrast between $C^\alpha$ regularity, for  $\alpha>0$, and the sole continuity of the exponent function.

\medskip

The article is organized as follows. 
In Section \ref{sec-upperbound}, we establish the upper bounds for  $S_f$ and $S_f^\geq$ (Theorem~\ref{th-main1}). Their optimality is proved in Section \ref{sec-optimalite} (Theorem~\ref{th-main2}). Section \ref{sec-prescr-1} is devoted to  the prescription of  continuous level-set profiles of $\alpha$-H\"older functions in the subcritical region $\beta \in (d-1,d-\alpha)$, while the range $\beta\geq d-\alpha$ is addressed in Section \ref{sec-prescr-cantor} (Theorems \ref{th-main3} and \ref{th-main-cantor} respectively). Section~\ref{sec-continuous} treats the continuous setting and establishes Theorem~\ref{th-main-continuous} and Corollary~\ref{cor-main6}.
Finally,  in Section \ref{sec-prescr-S_f}, we derive the prescription results for level-set dimension spectra from the preceding results (Theorems~\ref{th-main-continuous-prescription},
\ref{th-main-spectrum} and~\ref{th-main-super-spectrum}).

\mk\mk
\noindent {\bf AI statement}: GPT-5.6 Sol was used to create the illustrations and to improve the quality of the writing (grammar, spelling, and consistency of mathematical notations) throughout the article.  The authors evaluated the suggestions and take full responsibility for the results, proofs, and final text of the paper.

\section{Upper bounds for the level-set dimension spectra}
\label{sec-upperbound}

In this section, we prove Theorem~\ref{th-main1}. We fix $0<\alpha<1$ and a function $f\in C^\alpha(\zu^d,\R)$.

\subsection{Level sets of dimension less than $d-1$}

We first consider the restriction which is specific to dimensions $d\geq2$.

\begin{lemma}\label{lem-nonextremal-level}
Let $d\geq2$ and let $f:\zu^d\to\R$ be continuous. If
 $
\min f<y<\max f,
 $
then
 $
\dim_H L_f(y)\geq d-1.
 $
\end{lemma}
\begin{proof} Assume that $\min f<y<\max f$. Then both sets $\{f>y\}$ and $\{f<y\}$ are non-empty and   open in $[0,1]^d$. Hence the   boundary of $\{f>y\}$ separates two non-empty open subsets of $[0,1]^d$, and therefore has Hausdorff dimension at least $d-1$. By continuity of $f$, the frontier $\partial\{f>y\}$ is included in $  L_f(y)$, hence    $ \dim_H L_f(y)\geq d-1. $\end{proof}

It follows that, for every $0\leq\beta<d-1$,
\[
Y_f(\beta)\subset\{\min f,\max f\}.
\]
Hence $S_f(\beta)\leq0$. More precisely, if $Y_f(\beta)$ is non-empty for some $\beta<d-1$, then $\beta$ must be equal to either $
\dim_H L_f(\min f)$ or $ \dim_H L_f(\max f).
$
Consequently, there are at most two values $\beta\in[0,d-1)$ for which $Y_f(\beta)$ is non-empty.

\subsection{Upper bound for the upper spectrum}

We now prove the first item of Theorem \ref{th-main1}. When $\beta\leq d-\alpha$, the right-hand side is  $1$, so the estimate is immediate. Hence we    assume  that  $\beta>d-\alpha$.

By H\"older continuity, there exists a constant $C>0$ such that for every $x,x'\in\zu^d$,
\begin{equation}
\label{eq-holder}
|f(x)-f(x')|\leq C|x-x'|^\alpha .
\end{equation}
Without loss of generality, we also  assume that $f((0,\ldots,0))=0$ and   $C\in \N^*$.

By \eqref{eq-holder}, the graph of $f$ is contained in the rectangle $[0,1]^d\times[-\sqrt d C,\sqrt d C]$. We decompose this rectangle into smaller rectangles $R_{n,k,k'}=I_{n,k}\times\widetilde I_{n,k'}$ 
with disjoint interiors, where $n\geq1$, $k=(k_1,\ldots,k_d)\in\{0,1,\ldots,2^n-1\}^d$,  
$ 
k'\in\{-\lfloor C\sqrt d\,2^{n\alpha}\rfloor-1,\ldots,\lfloor C\sqrt d\,2^{n\alpha}\rfloor\}$, and 
\begin{align*}
   I_{n,k}=\prod_{i=1}^d[k_i2^{-n},(k_i+1)2^{-n}] \quad \mbox{ and }\quad 
\widetilde I_{n,k'}=[k'2^{-n\alpha},(k'+1)2^{-n\alpha}].
\end{align*}

For every $n\geq1$ and $y\in\R$, define
\begin{align}
\label{def-rect}
\calR_f(n)&=\{R_{n,k,k'}:\graph_f\cap R_{n,k,k'}\neq\emptyset\},\\
\calR_f(n,y)&=\{R_{n,k,k'}:\{(x,y)\in\zu^d\times\R:f(x)=y\}\cap R_{n,k,k'}\neq\emptyset\}.
\end{align}
  The set $\{(x,y)\in\zu^d\times\R:f(x)=y\}$ is the part of $\graph_f$ that contains the level set $L_f(y)\times\{y\}$.
By \eqref{eq-holder}, for each fixed pair $(n,k)$,  $\graph_f$ intersects at least one and at most $\lfloor\sqrt d C\rfloor+2$ rectangles   $R_{n,k,k'}$. So, there is a constant $C'>0$, depending only on $f$, such that
\begin{equation}
\label{count-rect}
2^{nd}\leq\#\calR_f(n)\leq C'2^{nd}.
\end{equation}

Fix $\varepsilon>0$ and let $y\in Y_f^{\geq}(\beta)$. Since
\[
\underline{\dim}_{B}L_f(y)\geq\dim_HL_f(y)\geq\beta,
\]
for infinitely many integers $n$ the number of multi-indices $k$ such that $I_{n,k}\cap L_f(y)\neq\emptyset$ is at least $2^{n(\beta-\varepsilon)}$.

For such an integer $n$, if $k'$ is such that $y\in\widetilde I_{n,k'}$ (there are at most 2 such indices), then
\begin{equation}
\label{ineg-card-1}
\#\big\{k\in\{0,\ldots,2^n-1\}^d:R_{n,k,k'}\in\calR_f(n,y)\big\}
\geq2^{n(\beta-\varepsilon)}.
\end{equation}

Call $\widetilde{\mathcal I}_n(\beta)=\big\{\widetilde I_{n,k'}:\ \#\{k:R_{n,k,k'}\in\calR_f(n)\}
\geq2^{n(\beta-\varepsilon)}\big\}$ 
the collection of the intervals $\widetilde I_{n,k'}$ for which   \eqref{ineg-card-1} is realized. Since the corresponding rectangles have disjoint interiors, \eqref{count-rect} gives
\[
\#\widetilde{\mathcal I}_n(\beta)
\leq C'2^{n(d-\beta+\varepsilon)}.
\]
Moreover, every $y\in Y_f^{\geq}(\beta)$ belongs to infinitely many intervals in the collections $\widetilde{\mathcal I}_n(\beta)$.

Let now
 $ 
s>\frac{d-\beta+\varepsilon}{\alpha}
$. For every integer $n$, the $s$-Hausdorff measure of $Y_f^\geq(\beta)$ is bounded by 
\begin{align*}
\mathcal H^s_{2^{-n\alpha}}(Y_f^{\geq}(\beta))
&\leq\sum_{m\geq n}\ \sum_{\widetilde I_{m,k'}\in\widetilde{\mathcal I}_m(\beta)}
|\widetilde I_{m,k'}|^s \leq C'\sum_{m\geq n}2^{m(d-\beta+\varepsilon)}2^{-m\alpha s}.
\end{align*}
The last term tends to zero as $n\to\infty$. Therefore
\[
S_f^\geq(\beta)= \dim_HY_f^{\geq}(\beta)\leq s.
\]
Since this holds for every  $s> \frac{d-\beta+\varepsilon}{\alpha}$, letting $\varepsilon\to0$ yields item (1) of Theorem~\ref{th-main1}.
Finally, $Y_f(\beta)\subset Y_f^{\geq}(\beta)$ for every $\beta$, so the second line of \eqref{upper-level} follows. Together with the first subsection, this proves Theorem~\ref{th-main1}.

\begin{remark}\label{rem-coarea}
Item (1) of Theorem~\ref{th-main1} can be deduced from the coarea  
inequality, which holds for every Lipschitz map $\phi:X\to Y$ between metric spaces and
all real exponents $0\leq t\leq s$ , see \cite[2.10.25]{Federer} or \cite[Theorem 1.1]{EH21}:  one has
\[
\int_Y\mathcal H^{s-t}\big(E\cap \phi^{-1}(y)\big)\,d\mathcal H^t(y)
\leq C(s,t)\,(\mathrm{Lip}\,\phi)^t\,\mathcal H^s(E).
\]
Indeed, a H\"older function $f\in C^\alpha(\zu^d,\R)$ is Lipschitz on the metric space
$X=(\zu^d,d_\alpha)$, where $d_\alpha(x,x')=|x-x'|^\alpha$, whose Hausdorff measures satisfy $\mathcal H^u_X=c_u\,\mathcal H^{\alpha u}$.
Taking $s=d/\alpha$ and $t=(d-\beta)/\alpha$ with $\beta\in(d-\alpha,d]$ yields
\[
\int_{\R}\mathcal H^{\beta}\big(L_f(y)\big)\,d\mathcal H^{(d-\beta)/\alpha}(y)<+ \infty,
\]
hence $\mathcal H^{(d-\beta)/\alpha}\big(\{y:\dim_HL_f(y)>\beta\}\big)=0$, which gives item (1).
For $\beta=d-\alpha$, it is more or less a classical fact that $\mathcal H^{d-\alpha}(L_f(y))<\infty$ for
Lebesgue-almost every $y$. 
\end{remark}

\section{Optimality of the dimension of level sets}
\label{sec-optimalite}

We now prove Theorem~\ref{th-main2}. We first discuss the one-dimensional case, the higher dimensional case is treated separately in Section \ref{sec-optimalite-high-dimension}.

In the range $0<\beta<1-\alpha$, in this section we only prove that it is possible to reach the maximal possible value 1. The fact that smaller dimensions can be reached follows from Theorem \ref{th-main3}, and is obtained in Section \ref{sec-optimalite-high-dimension}. This situation  is already covered by classical examples coming from fractional Brownian motion. Indeed, let $H=1-\beta>\alpha$ and let $B^H$ be a fractional Brownian motion with Hurst parameter $H$. Almost surely, its sample paths are $\alpha$-H\"older continuous on compact intervals, and classical results on the Hausdorff dimension of its level sets \cite{MP87,Xiao97} imply that the set of levels $y$ for which
\[
\dim_H L_{B^H}(y)=1-H=\beta
\]
has positive Lebesgue measure. Hence $S_{B^H}(\beta)=1$, and   \eqref{upper-level} is optimal when $\beta<1-\alpha$.

The critical value $\beta=1-\alpha$ is also attainable. Rajala ~\cite{Raj26} constructed, for every $0<\alpha<1$, an $\alpha$-H\"older function $R_\alpha$ on the real line such that every level set ({\em resp.} almost every level set) has positive ({\em resp.} finite) $(1-\alpha)$-dimensional Hausdorff measure. Thus, for $R_\alpha$,
\[
\dim_H L_{R_\alpha}(y)=1-\alpha
\]
for Lebesgue-almost every $y$, and consequently $S_{R_\alpha}(1-\alpha)=1$.

\smallskip

The rest of this section is devoted to the case $\beta\geq1-\alpha$. The construction below also applies at the critical value $\beta=1-\alpha$ and yields all the admissible values of $S_f(1-\alpha)$.

We fix $0<\alpha<1$, $\beta\in[1-\alpha,1)$ and
$0\leq\delta\leq(1-\beta)/\alpha$ for the rest of the proof.

For every integer $n\geq1$, let $m_{n,\beta}$ be the unique integer such that
\begin{equation}\label{def-mnbeta}
 1/2\leq 2^n2^{-n/\beta}2^{m_{n,\beta}}<1.
\end{equation}
Then
\begin{equation}\label{asymp-mnbeta}
m_{n,\beta}=n\left( 1/\beta-1\right)+O(1), \quad \mbox{ with } O(1)<0.
\end{equation}
Choose $n_0$ large enough so that $m_{n,\beta}\geq2$ for every $n\geq n_0$, and set for every integer $p$
\begin{eqnarray}\label{def-np}
n_p=n_0+p,\qquad
\lambda_p=2^{-n_p/\beta},\qquad
N_p=2^{n_p}-1,\\
\label{def-mp}
\widetilde m_p=
\min\left(
\left\lfloor\frac{n_p\delta\alpha}{\beta}\right\rfloor,
 m_{n_p,\beta}-2
\right),
\qquad
\mu_p=2^{\widetilde m_p}.
\end{eqnarray}
Notice that $N_p$ is odd. Moreover, one has
\begin{equation}\label{limit-mp}
\frac{\widetilde m_p}{n_p}\longrightarrow
\frac{\delta\alpha}{\beta}.
\end{equation}

\subsection{The elementary pattern}
We build a function $g_p$ that will be used as a pattern in the construction of a function $F$ that will satisfy $S_F(\beta)=\delta$.
For an integer $p$, set
\[
r_p=\lambda_p^\alpha,\qquad
a_p=N_p\mu_p\lambda_p,
\qquad b_p=\mu_pr_p.
\]
The function $g_p$ will oscillate in a controlled manner on the interval $[0,a_p]$ and then be affine on $[a_p,1]$. By \eqref{def-mnbeta} and \eqref{def-mp},
\begin{equation}\label{free-space}
a_p<N_p2^{m_{n_p,\beta}-2}\lambda_p< 1/4.
\end{equation}
Also, using $m_{n_p,\beta}<n_p(1/\beta-1)$ and
$\beta\geq1-\alpha$,
\begin{equation}\label{vertical-space}
b_p\leq 2^{m_{n_p,\beta}-2}\lambda_p^\alpha
<\frac14\,2^{-n_p(\alpha+\beta-1)/\beta}\leq\frac14.
\end{equation}

For $j\in\{0,\ldots,\mu_p-1\}$ and
$k\in\{0,\ldots,N_p-1\}$, let
\begin{eqnarray*}
I_{p,j,k}& = & [(jN_p+k)\lambda_p,(jN_p+k+1)\lambda_p]\\
J_{p,j}& =& [jr_p,(j+1)r_p].  
\end{eqnarray*}
The intervals $I_{p,j,k}$ will be called the (horizontal) {\em active} intervals of the elementary pattern. On $I_{p,j,k}$ we define an affine function whose image is the (vertical) interval $J_{p,j}$, increasing when $k$ is even and decreasing when $k$ is odd. More precisely, for $x\in I_{p,j,k}$, one has
\begin{equation}\label{def-gp}
g_p(x)=
\begin{cases}
 jr_p+\lambda_p^{\alpha-1}\big(x-(jN_p+k)\lambda_p\big),
 & k \text{ even},\\[1mm]
 (j+1)r_p-\lambda_p^{\alpha-1}\big(x-(jN_p+k)\lambda_p\big).
 & k \text{ odd}.
\end{cases}
\end{equation}

Since $N_p$ is odd, the last affine piece corresponding to $J_{p,j}$ ends at height $(j+1)r_p$, which is also the initial height of the first affine piece corresponding to $J_{p,j+1}$. Hence all the oscillating blocks fit continuously. On the remaining interval, referred to as a {\em stopping} interval, 
\[
I_{p,*}=[a_p,1]
\]
we define $g_p$ to be the affine increasing function joining $(a_p,b_p)$ to $(1,1)$. Thus $g_p:[0,1]\to[0,1]$ is continuous, $g_p(0)=0$, $g_p(1)=1$, and every vertical  $J_{p,j}$ is crossed exactly $N_p$ times.


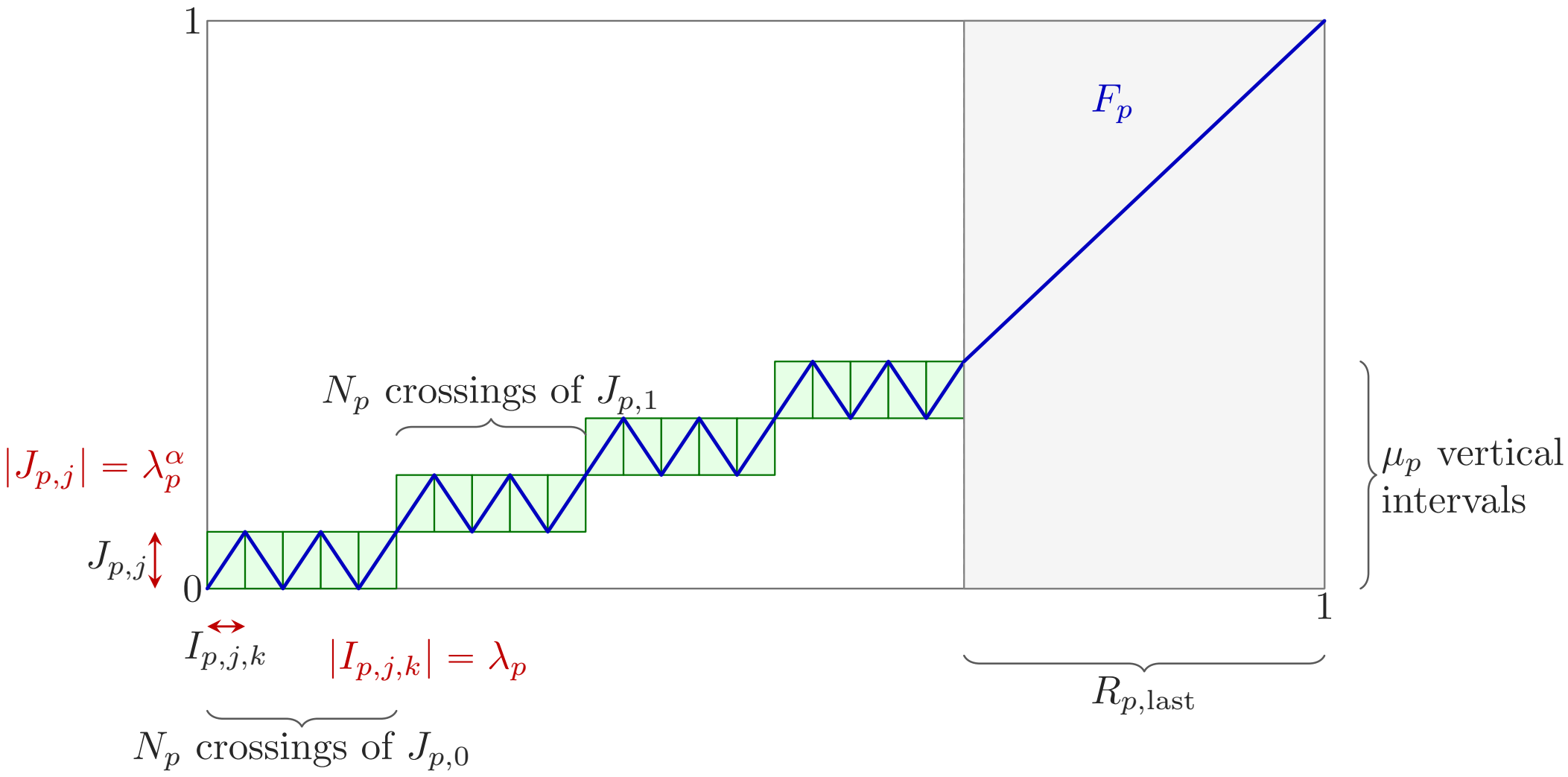
\begin{figure}[ht!]
\centering
\begin{tikzpicture}[ls base,x=0.8cm,y=0.70cm]

\def\dx{0.42}
\def\dy{0.72}
\def\N{5}
\def\M{4}

\pgfmathsetmacro{\ActW}{\M*\N*\dx}

\draw[ls frame] (0,0) rectangle (12.4,7.2);

\node[left]  at (0,0)   {$0$};
\node[left]  at (0,7.2) {$1$};
\node[below] at (12.4,0) {$1$};

\draw[ls guide] (\ActW,0) -- (\ActW,7.2);

\foreach \j in {0,...,3}{
  \foreach \k in {0,...,4}{
    \pgfmathsetmacro{\x}{(\j*\N+\k)*\dx}
    \pgfmathsetmacro{\y}{\j*\dy}
    \draw[ls active] (\x,\y) rectangle ++(\dx,\dy);
  }
}

\draw[ls graph]
(0,0)
-- (\dx,\dy)
-- ({2*\dx},0)
-- ({3*\dx},\dy)
-- ({4*\dx},0)
-- ({5*\dx},\dy)
-- ({6*\dx},{2*\dy})
-- ({7*\dx},\dy)
-- ({8*\dx},{2*\dy})
-- ({9*\dx},\dy)
-- ({10*\dx},{2*\dy})
-- ({11*\dx},{3*\dy})
-- ({12*\dx},{2*\dy})
-- ({13*\dx},{3*\dy})
-- ({14*\dx},{2*\dy})
-- ({15*\dx},{3*\dy})
-- ({16*\dx},{4*\dy})
-- ({17*\dx},{3*\dy})
-- ({18*\dx},{4*\dy})
-- ({19*\dx},{3*\dy})
-- ({20*\dx},{4*\dy});

\draw[ls stopping] (\ActW,0) rectangle (12.4,7.2);
\draw[ls graph] (\ActW,{4*\dy}) -- (12.4,7.2);

\node[ls graph label] at (10.05,6.15) {$F_p$};

\draw[ls measure]
  (0,-0.48) -- (\dx,-0.48)
  node[midway,below] {$I_{p,j,k}$};

\draw[ls measure]
  (-0.58,0) -- (-0.58,\dy)
  node[midway,left] {$J_{p,j}$};

\node[ls measure label] at (2.45,-0.9)
  {$|I_{p,j,k}|=\lambda_p$};

\node[ls measure label] at (-1.25,1.5)
  {$|J_{p,j}|=\lambda_p^\alpha$};

\draw[ls brace,decoration={brace,mirror,amplitude=4pt}]
(0,-1.55) -- ({\N*\dx},-1.55)
node[midway,below=4pt]
{$N_p$ crossings of $J_{p,0}$};

\draw[ls brace,decoration={brace,amplitude=4pt}]
({\N*\dx},1.95) -- ({2*\N*\dx},1.95)
node[midway,above=4pt]
{$N_p$ crossings of $J_{p,1}$};

\draw[ls brace,decoration={brace,mirror,amplitude=4pt}]
(\ActW,-0.85) -- (12.4,-0.85)
node[midway,below=4pt]
{$R_{p,\mathrm{last}}$};

\draw[ls brace,decoration={brace,mirror,amplitude=4pt}]
(12.8,0) -- (12.8,{4*\dy})
node[midway,right=4pt,align=left]
{$\mu_p$ vertical\\intervals};

\end{tikzpicture}
\caption{
Elementary pattern used at generation $p$.
The last rectangle corresponds to the affine part on which the iterative
construction stops.
}
\label{fig:elementary-pattern}
\end{figure}

We shall use the following estimate uniformly in $p$.

\begin{lemma}\label{lem-uniform-pattern}
There exists $C>0$, independent of $p$, such that for every $x,x'\in[0,1]$,
\[
|g_p(x)-g_p(x')|\leq C|x-x'|^\alpha.
\]
\end{lemma}

\begin{proof}
On the  active part $[0,a_p]$, the function $g_p$ is continuous and piecewise affine, and every slope has absolute value $\lambda_p^{\alpha-1}$. Hence, for every $x,x'\in [0,a_p]$ with  $|x-x'|\leq\lambda_p$,
\[
|g_p(x)-g_p(x')|
\leq \lambda_p^{\alpha-1}|x-x'|
\leq |x-x'|^\alpha.
\]

Call $I_{p,j}=\bigcup_{k=0}^{N_p-1}I_{p,j,k}$  the union of  the $N_p$ consecutive active intervals corresponding to a fixed $J_{p,j}$. We refer to $I_{p,j}$ as a {\em block}. The oscillation of $g_p$ on $I_{p,j}$  is exactly $r_p=\lambda_p^\alpha$. If $x\in I_{p,j}$ and $x'\in I_{p,j+q}$   with $q\geq2$, then
\[
|g_p(x)-g_p(x')|\leq(q+1)r_p,
 \ \mbox{ and } \
|x-x'|\geq(q-1)N_p\lambda_p.
\]
Therefore
\[
\frac{|g_p(x)-g_p(x')|}{|x-x'|^\alpha}
\leq C\frac{q^{1-\alpha}}{N_p^\alpha}
\leq C\frac{\mu_p^{1-\alpha}}{N_p^\alpha}.
\]
Now $N_p\geq2^{n_p-1}$ and, by \eqref{def-mnbeta},
$
\mu_p\leq2^{m_{n_p,\beta}}<2^{n_p(1/\beta-1)}.
$
Consequently,
\[
\frac{\mu_p^{1-\alpha}}{N_p^\alpha}
\leq 2^\alpha 2^{n_p(1-\alpha-\beta)/\beta},
\]
which is uniformly bounded since $\beta\geq1-\alpha$. 

The case of points in the same $I_{p,j}$ or belonging to two consecutive $I_{p,j}$ and $I_{p,j+1}$ follows either from the first estimate, when $|x-x'|\leq\lambda_p$, or from the fact that the oscillation over two neighboring $I_{p,j}$ is at most $2r_p$, when $|x-x'|\geq\lambda_p$.

Finally, by \eqref{free-space}, the stopping interval $I_{p,*}$ has length at least $3/4$. The slope of $g_p$ there is at most $4/3$. Hence the required estimate also holds on $I_{p,*}$. If one point belongs to the active part and the other to $I_{p,*}$, we split at $a_p$ and use the two preceding estimates. 
\end{proof}

\subsection{The iterative construction}

For every $p,j,k$, let $\phi_{p,j,k}:[0,1]\to I_{p,j,k}$ be the affine map defined by
\[
\phi_{p,j,k}(x)=
\begin{cases}
(jN_p+k)\lambda_p+\lambda_px,&k\text{ even},\\
(jN_p+k+1)\lambda_p-\lambda_px,&k\text{ odd},
\end{cases}
\]
and let
\[
\psi_{p,j}(y)=jr_p+r_py.
\]
These definitions are made so that the mappings $S_{p,j,k}$ defined by
\[
S_{p,j,k}(x,y)=\bigl(\phi_{p,j,k}(x),\psi_{p,j}(y)\bigr)
\]
send $[0,1]^2$ onto $I_{p,j,k}\times J_{p,j}$. Notice that the horizontal map is reversed when $k$ is odd; this   produces the successive oscillations and ensures continuity of the function.

  For $p\geq 1$, $1\leq q\leq p$, $0\leq j_q\leq\mu_q-1$ and $0\leq k_q\leq N_q-1$, set 
\begin{align}
\label{def-indices}
&\mathbf j=(j_1,\ldots,j_p),\qquad
\mathbf k=(k_1,\ldots,k_p),
\end{align} and 
\begin{align*}
  S_{\mathbf j,\mathbf k}
=S_{1,j_1,k_1}\circ\cdots\circ S_{p,j_p,k_p}, \quad \phi_{\mathbf j,\mathbf k}
=\phi_{1,j_1,k_1}\circ\cdots\circ \phi_{p,j_p,k_p}, \quad \psi_{\mathbf j}
=\psi_{1,j_1}\circ\cdots\circ \psi_{p,j_p}.
\end{align*}
Then define
\[
R_{\mathbf j,\mathbf k}
=S_{\mathbf j,\mathbf k}([0,1]^2)
=(\phi_{\mathbf j,\mathbf k}\times 
\psi_{\mathbf j}) ([0,1]^2)
=I_{\mathbf j,\mathbf k}\times J_{\mathbf j}.
\]
The   $R_{\mathbf j,\mathbf k}$ and   $I_{\mathbf j,\mathbf k}$  are called the active rectangles and active intervals of generation $p$. Stopping intervals arise when, at some generation $q$, the stopping interval $I_{q,*}$ of the elementary pattern is selected; they are not included in the multi-index notation \eqref{def-indices};  the corresponding rectangles are also called  stopping rectangles.
Observe that the vertical interval $J_{\mathbf{j}}$ depends only on $\mathbf j$, whereas the horizontal interval $I_{\mathbf j,\mathbf k}$ depends on both indices. If
\[
\Lambda_p=\prod_{q=1}^p\lambda_q,
\]
then one checks immediately that 
\begin{equation}\label{side-lengths}
|I_{\mathbf j,\mathbf k}|=\Lambda_p,
\qquad
|J_{\mathbf j}|=\Lambda_p^\alpha.
\end{equation}

We now define the sequence $(F_p)_{p\geq1}$. Set $F_1=g_1$. Suppose $F_{p-1}$ has been constructed. Inside every active rectangle $R_{\mathbf j,\mathbf k}$ of generation $p-1$, with $|\mathbf j|=|\mathbf k|=p-1$, replace the affine graph of $F_{p-1}$ by the affine image under $S_{\mathbf j,\mathbf k}$ of the graph of $g_p$. Equivalently, for $x\in I_{\mathbf j,\mathbf k}$,
\begin{equation}\label{recursive-Fp}
F_p(x)=
\psi_{\mathbf j}\circ g_p\circ
\phi_{\mathbf j,\mathbf k}^{-1}(x),
\end{equation}
where $S_{\mathbf j,\mathbf k}=(\phi_{\mathbf j,\mathbf k},\psi_{\mathbf j})$ as above.
On every stopping interval, the function is left unchanged. This completely defines $F_p$ on $\zu$.

Since $g_p(0)=0$ and $g_p(1)=1$, the new graph has the same endpoints as the affine piece it replaces, so $F_p$ is continuous. Moreover, for every active rectangle $R_{\mathbf j,\mathbf k}$ of generation $q\leq p$,
\begin{equation}\label{stable-rectangles}
F_p(I_{\mathbf j,\mathbf k})=J_{\mathbf j},
\end{equation}
and this relation remains true for every later refinement. In particular, the oscillation of every   $F_r$, $r\geq p$, on an active interval of generation $p$ is exactly $\Lambda_p^\alpha$.

\subsection{H\"older regularity}
\label{sec-prescr-holder}

\begin{lemma}\label{lem-convergence-section3}
The sequence $(F_p)_{p\geq1}$ converges uniformly to a function
$F\in C^\alpha([0,1],[0,1])$.
\end{lemma}

\begin{proof}
If $x$ belongs to a  stopping interval of generation $p$, then $F_q(x)=F_p(x)$ for every     $q\geq p$. Otherwise $x$ belongs to an active interval of generation $p$, and by \eqref{stable-rectangles} both $F_p(x)$ and $F_q(x)$, $q\geq p$, belong to the same vertical interval of length $\Lambda_p^\alpha$. Hence
\[
\|F_q-F_p\|_\infty\leq \Lambda_p^\alpha\longrightarrow0,
\]
and $(F_p)_{p\geq 1}$ converges uniformly to a continuous function $F$.

We next prove a uniform estimate near the endpoints of active intervals. Let $R_{\mathbf{j},\mathbf{k}}$ be an active rectangle of generation $p$, and let $e$ be an endpoint of the associated active interval $I_{\mathbf{j},\mathbf{k}}$. Recall that $S_{\mathbf{j},\mathbf{k}}=(\phi_{\mathbf{j},\mathbf{k}},\psi_{\mathbf{j}})$ sends $\zu^2$ onto $R_{\mathbf{j},\mathbf{k}}$. We assume without loss of generality that the horizontal coordinate is not reversed by $\Phi_{\mathbf j,\mathbf k}$

Suppose first that $e=\phi_{\mathbf{j},\mathbf{k}}(1)$. The active part of the next pattern is contained in
\[
\phi_{\mathbf{j},\mathbf{k}}([0,a_{p+1}]),
\qquad \mbox{ with } a_{p+1}< 1/4.
\]
Hence, recalling \eqref{side-lengths}, for $x\in \phi_{\mathbf{j},\mathbf{k}}([0,a_{p+1}])$,
 $ 
|x-e|\geq (1-a_{p+1})\Lambda_p\geq \frac{3}{4} \Lambda_p,
$ 
and, since $F(x)$ and $F(e)$ belong to the same vertical interval of length $\Lambda_p^\alpha$, 
\[
|F(x)-F(e)|\leq \Lambda_p^\alpha
\leq \left(\frac43\right)^\alpha |x-e|^\alpha.
\]
On the stopping part, $F$ is affine and its slope is bounded by $C\Lambda_p^{\alpha-1}$. Hence, since $\alpha-1<0$ and $|x-e|\leq \Lambda_p$, one has
\[
|F(x)-F(e)|\leq C\Lambda_p^{\alpha-1}|x-e|
\leq C|x-e|^\alpha.
\]

Suppose now that $e=\phi_{\mathbf{j},\mathbf{k}}(0)$ and let $x\neq e$. Let $p'>p$ be the first generation at which $x$ and $e$ do not belong to the same active interval. One necessarily has
\[
|x-e|\geq \Lambda_{p'-1}\lambda_{p'}=\Lambda_{p'}.
\]
By Lemma~\ref{lem-uniform-pattern}, applied after rescaling inside the common active interval of generation $p'-1$,
\[
|F_{p'}(x)-F_{p'}(e)|\leq C|x-e|^\alpha.
\]
Moreover, either $x$ belongs to a stopping interval at generation $p'$, in which case $F(x)=F_{p'}(x)$, or it belongs to an active interval of generation $p'$, in which case
\[
|F(x)-F_{p'}(x)|\leq \Lambda_{p'}^\alpha\leq |x-e|^\alpha.
\]
Since the value at the endpoint $e$ is never modified at a further generation, $F(e)=F_{p'}(e)$. Thus, in all cases, for some  constant $C_0$ independent of $p$, $e$ and $x$,
\begin{equation}\label{endpoint-holder}
|F(x)-F(e)|\leq C_0|x-e|^\alpha.
\end{equation}

The same estimate holds when $e$ is an endpoint of a stopping interval: on such an interval $F$ is affine with slope bounded by $C\Lambda_p^{\alpha-1}$, and therefore, using the above arguments,
\[
|F(x)-F(e)|\leq C\Lambda_p^{\alpha-1}|x-e|\leq C|x-e|^\alpha.
\]

We can now prove the global estimate. Let $x<x'$. Consider the   active interval $I$ of maximal generation $p$ containing both points; if they already separate at the first generation, take $I=[0,1]$. At the next refinement inside $I$, the two points belong to distinct (active or stopping) intervals of generation $p+1$. Let $e$ be the endpoint of the piece containing $x$ in the direction of $x'$, and let $e'$ be the endpoint of the piece containing $x'$ in the direction of $x$. In particular, 
$
x\leq e\leq e'\leq x'.
$
The values of $F$ at $e$ and $e'$  coincide with those of $F_{p+1}$. Hence, Lemma~\ref{lem-uniform-pattern}, after rescaling to $I$,   gives
\[
|F(e)-F(e')| =|F_{p+1}(e)-F_{p+1}(e')| \leq C|e-e'|^\alpha.
\]
Using \eqref{endpoint-holder} on both sides, the triangle inequality allows to conclude that
\[
|F(x)-F(x')|
\leq C_0|x-e|^\alpha+C|e-e'|^\alpha+C_0|e'-x'|^\alpha
\leq C_1|x-x'|^\alpha,
\]
so $F\in C^\alpha([0,1])$.
\end{proof}

\subsection{Dimension of the level sets}

For every $p\geq1$ and $j\in\{0,\ldots,\mu_p-1\}$, set
\[
\sigma_{p,j}(y)=\lambda_p^\alpha y+j\lambda_p^\alpha.
\]
For a vertical word $\mathbf j=(j_1,\ldots,j_p)$, define
\[
J_{\mathbf j}
=\sigma_{1,j_1}\circ\cdots\circ\sigma_{p,j_p}([0,1]),
\]
and put
\[
V_p=\bigcup_{|\mathbf j|=p}J_{\mathbf j},
\qquad
V=\bigcap_{p\geq1}V_p.
\]
The   $V_p$ form a decreasing sequence of  compact sets. Every $J_{\mathbf j}$ has length $\Lambda_p^\alpha$, and there are
\[
M_p=\prod_{q=1}^p\mu_q
=2^{\sum_{q=1}^p\widetilde m_q}
\]
such intervals at generation $p$ with disjoint interiors. The Cantor set $V$ contains those points that will be the level sets of $F$ of dimension $\beta$.

We first settle a small point concerning the endpoints of the vertical intervals $J_{\mathbf j}$.

\begin{lemma}\label{lem-vertical-address}
Every $y\in V$ has a unique infinite vertical coding
\[
\mathbf j(y)=(j_1,j_2,\ldots), \ \ j_p\in\{0,...,\mu_p-1\},
\]
such that
$
y\in J_{j_1,\ldots,j_p}
$ for every $p\geq1$.
\end{lemma}

\begin{proof}
Existence follows from the decreasingness and compactness of the $V_p$.   

Assume that two infinite codings first differ at generation $p$. Then $y$ is the common endpoint of two consecutive vertical intervals $J_{(j_1,...,j_{p-1},j_p)}$, and $J_{(j_1,..j_{p-1},j_p+1)}$. One has $y=\psi_{(j_1,..j_{p-1},j_p)}(1)=\psi_{(j_1,..j_{p-1},j_p+1)}(0)$. But a continuation inside $J_{(j_1,..j_{p-1},j_p)}$ would require, at the next generation, that 
 $$
\psi_{(j_1,..j_{p-1},j_p)}(1)\in \bigcup_{j=0}^{\mu_{p+1}-1}\psi_{(j_1,..j_{p-1},j_p,j)}(\zu) 
\subset \psi_{(j_1,..j_{p-1},j_p)}([0,b_{p+1}]),$$ with $ b_{p+1}\leq 1/4,
$ 
a contradiction,   since $\psi_{(j_1,..j_{p-1},j_{p+1})}(\zu) \cap \psi_{(j_1,..j_{p-1},j_p)}([0,b_{p+1}]) =\emptyset$. Hence only the coding through the upper interval can be continued indefinitely.
\end{proof}

\begin{lemma}\label{lem-dim-V}
One has
$
\dim_HV=\delta.
$
\end{lemma}

\begin{proof}
This is a standard  Cantor construction. The basic intervals at generation $p$ all have length $\Lambda_p^\alpha$, their interiors are disjoint,   the only possible intersections are common endpoints, and there are $M_p$ such intervals in $V_p$. Moreover,
\[
\frac{n_p}{\sum_{q=1}^p n_q}\longrightarrow0.
\]
Calling $J$ any interval of $V_p$, and recalling \eqref{def-mp}, the standard   dimension formula (see for instance \cite{Falconer})  gives
\[
\dim_HV
=
\lim_{p\to\infty}
\frac{ \log \# V_p}
{-\log|J|}
=
\lim_{p\to\infty}
\frac{\log M_p}
{-\log \Lambda_p^\alpha}
=
\lim_{p\to\infty}
\frac{\sum_{q=1}^p\widetilde m_q}
{(\alpha/\beta)\sum_{q=1}^p n_q}.
\]
By \eqref{limit-mp}, the last quotient tends to $\delta$, and the Lemma is proved.
\end{proof}

For every  word $\mathbf j=(j_1,\ldots,j_p)$, the vertical interval $J_{\mathbf j}$ is the vertical projection of exactly
\begin{equation}\label{number-horizontal-copies}
Q_p=\prod_{q=1}^pN_q
\end{equation}
active rectangles of generation $p$. This is immediate by induction, since every $J_{p,j}$ is crossed exactly $N_p$ times in the elementary pattern.

For $y\in V$, let $\mathbf j(y)=(j_1,j_2,\ldots)$ be its unique infinite vertical address, and let
\[
\mathcal I_p(y)=
\left\{
I_{\mathbf j(y)|p,\mathbf k}:
0\leq k_q\leq N_q-1,\ 1\leq q\leq p
\right\},
\]
where $\mathbf j(y)|p=(j_1,\ldots,j_p)$. Set
\begin{equation}\label{def-Ky}
K_y=\bigcap_{p\geq1}
\bigcup_{I\in\mathcal I_p(y)}I.
\end{equation}

\begin{lemma}\label{lem-dim-Ky}
For every $y\in V$,
 $ 
\dim_HK_y=\beta.$
\end{lemma}

\begin{proof}
At generation $p$, the set in \eqref{def-Ky} consists of $Q_p$ basic intervals of length $\Lambda_p$ with disjoint interiors.  The same standard arguments as above yield 
\[
\dim_HK_y
=
\lim_{p\to\infty}
\frac{\log  Q_p}
{-\log \Lambda_p}.
=
\lim_{p\to\infty}
\frac{\sum_{q=1}^p\log N_q}
{-\sum_{q=1}^p\log\lambda_q}.
\]
Since $N_q=2^{n_q}-1$, one has
\[
\log N_q=n_q\log2+O(2^{-n_q}),
\qquad
-\log\lambda_q=\frac{n_q}{\beta}\log2,
\]
which proves the lemma when combined with the previous formula.
\end{proof}

We  prove that $K_y$ coincides with the level set $L_F(y)$, up to at most the countable set 
\begin{equation}\label{def-E}
E=\bigcup_{p\geq1}
\bigcup_{|\mathbf j|=|\mathbf k|=p}
\partial I_{\mathbf j,\mathbf k}.
\end{equation}

\begin{lemma}\label{lem-levelsets-section3}
For every $y\in V$, $L_F(y)\setminus E \subset K_y \subset L_F(y)$, and 
$
\dim_HL_F(y)=\beta.
$

Otherwise, if $y\notin V$, then $L_F(y)$ is finite.
\end{lemma}

\begin{proof}
Fix $y\in V$. We first prove that
$
K_y\subset L_F(y).
$

If $x\in K_y$, then for every $p$ there is an active interval
$I\in\mathcal I_p(y)$ containing $x$. By \eqref{stable-rectangles},
\[
F(x)\in J_{\mathbf j(y)|p}.
\]
Since these vertical intervals are nested, have lengths $\Lambda_p^\alpha\to0$, and all contain $y$, their intersection is $\{y\}$. Therefore the continuity of $F$ implies that $F(x)=y$, and $x\in L_F(y)$.

\smallskip

Next we prove  $L_F(y)\setminus E \subset K_y$. Take  $x\in L_F(y)\setminus E$. We   claim that $x$ remains active at every generation. Indeed, suppose that $x$ enters a stopping interval at generation $p+1$, inside an active rectangle $R_{\mathbf j,\mathbf k}$ of generation $p$. The construction ensures that on one side, 
$ 
F(x)\in\psi_{\mathbf j}([b_{p+1},1]),
$ 
whereas on the other side, since $y\in V$ and $y\in J_{\mathbf j}$, $ 
y\in\psi_{\mathbf j}([0,b_{p+1}]).
$ 
Hence $F(x)=y$ is possible only at the common endpoint $b_{p+1}$, which corresponds to the boundary between the active and stopping parts; therefore $x\in E$, a contradiction.

Thus $x$ belongs to an active interval at every generation. Since $x\notin E$, this interval is unique at each generation. The corresponding vertical intervals form an infinite vertical coding of $F(x)=y$, which is necessarily $\mathbf j(y)$ by Lemma~\ref{lem-vertical-address}. Hence, for every $p$,
\[
x\in\bigcup_{I\in\mathcal I_p(y)}I,
\]
and therefore $x\in K_y$.

Since $E$ is countable, Lemma~\ref{lem-dim-Ky} gives
\[
\dim_HL_F(y)=\dim_HK_y=\beta.
\]

Finally, for $y\notin V$, we prove that $L_f(y)$ is finite. Since $V_p\downarrow V$, there exists $p_0$ such that $y\notin V_{p_0}$. By \eqref{stable-rectangles}, any point ${\widetilde y}$    active at generation $p_0$ is such that $F({\widetilde y})$  belongs to  one of the vertical intervals forming $V_{p_0}$,  and therefore cannot belong to $L_F(y)$. Hence every point of $L_F(y)$ lies in one of the  stopping intervals of first $p_0$ generations. There are only finitely many such intervals, and $F$ is strictly monotone on each of them. Hence the result.
\end{proof}

By Lemmas~\ref{lem-dim-V} and~\ref{lem-levelsets-section3},
 $
Y_F(\beta)=V$ and $
\dim_HY_F(\beta)=\delta
$, which proves the one-dimensional assertion of Theorem~\ref{th-main2} in the range $\beta\geq1-\alpha$.

\subsection{The case $\beta=0$}
We now construct, for every $\delta\in[0,1]$, a function
$f\in C^\alpha([0,1],[0,1])$ such that
$
S_f(0)=\delta.
$
Let $K\subset[0,1]$ be a compact perfect nowhere dense set containing
$0$ and $1$ and satisfying
$
\dim_H K=\delta.
$
Let $D$ be the countable set of endpoints of the connected components
of $[0,1]\setminus K$.

Let $R_\alpha:[0,1]\to[0,1]$ be Rajala's $\alpha$-H\"older
function~\cite{Raj26}, normalized so that
$
R_\alpha(0)=0$, $R_\alpha(1)=1,
$
and such that for every $x,x'$,  $|R_\alpha(x)-R_\alpha(x')|\leq C|x-x'|^\alpha
$ and
\begin{equation}\label{rajala-positive-levels}
\qquad\text{for every }t\in[0,1], \qquad \mathcal H^{1-\alpha}\bigl(L_{R_\alpha}(t)\bigr)>0.
\end{equation}
For $x\in K$, set $f(x)=x$. If $(a,b)$ is a connected component of
$[0,1]\setminus K$, define
\begin{equation}\label{def-zero-level-construction}
\mbox{for every }x\in[a,b],\qquad
f(x)=a+(b-a)R_\alpha\left(\frac{x-a}{b-a}\right).
\end{equation}
The definitions agree at $a$ and $b$, hence $f$ is continuous.
If $x,x'\in[a,b]$, then
\[
|f(x)-f(x')|
\leq C(b-a)^{1-\alpha}|x-x'|^\alpha
\leq C|x-x'|^\alpha.
\]
If $x<x'$ do not belong to the same  interval complementary to $K$, choose
$e,e'\in K$ with
\[
x\leq e\leq e'\leq x'
\]
such that $x,e$, respectively $e',x'$, either coincide or belong to
the closure of the same complementary interval. Since $f$ is the
identity on $K$,
\[
\begin{split}
|f(x)-f(x')|
&\leq
C|x-e|^\alpha+|e-e'|+C|e'-x'|^\alpha 
 \leq C'|x-x'|^\alpha.
\end{split}
\]
Thus $f\in C^\alpha([0,1],[0,1])$.

If $y\notin K$, then $y$ belongs to a unique complementary interval
$(a,b)$. Since every complementary interval is mapped into itself,
\eqref{def-zero-level-construction} gives
\[
L_f(y)
=
a+(b-a)L_{R_\alpha}\left(\frac{y-a}{b-a}\right).
\]
Therefore, by \eqref{rajala-positive-levels},
$
\dim_H L_f(y)\geq 1-\alpha>0.
$

If $y\in K\setminus D$, then $y$ cannot belong to any   closed
complementary intervals $[a,b]$. Hence
$
L_f(y)=\{y\}$
and  
$
\dim_H L_f(y)=0.
$

 Finally, if $y\in D$, then $y$ is an endpoint of some complementary
interval $(a,b)$. Hence $L_f(y)$ contains a rescaled copy of
$L_{R_\alpha}(0)$ or $L_{R_\alpha}(1)$, and
$
\dim_H L_f(y)\geq 1-\alpha>0.
$
Consequently,
$
Y_f(0)=K\setminus D.
$
Finally, since $D$ is countable, one concludes that
\[
S_f(0)
=
\dim_H Y_f(0)
=
\dim_H(K\setminus D)
=
\dim_H K
=
\delta.
\]

\subsection{The higher-dimensional case}
\label{sec-optimalite-high-dimension}

We now complete the proof of Theorem~\ref{th-main2}. The upper bound   $S_f(\beta)\leq0$  when  $0\leq \beta<d-1$ is dealt with by   Lemma~\ref{lem-nonextremal-level}. Let us prove it is sharp. For this, take  $0\leq\beta<d-1$ and any compact set $K\subset(0,1)^d$ with $\dim_HK=\beta$. The mapping    $f(x)=\operatorname{dist}(x,K)$ is Lipschitz, so it belongs to $C^\alpha(\zu^d)$   and $L_f(0)=K$. Hence $0\in Y_f(\beta)$ and   $S_f(\beta)=0$.

It remains to consider the case when $\beta\geq d-1$. Set $ \gamma=\beta-(d-1)\in[0,1]$. Let $g:[0,1]\to\R$ be an $\alpha$-H\"older function and define
\[
f(x_1,\ldots,x_d)=g(x_1).
\]
Then $f\in C^\alpha(\zu^d)$ and, for every $y$, $ L_f(y)=L_g(y)\times[0,1]^{d-1}$, which implies  $ \dim_HL_f(y)=\dim_HL_g(y)+d-1$.
Consequently,
\begin{equation}\label{product-spectrum}
Y_f(\beta)=Y_g(\gamma),
\qquad
S_f(\beta)=S_g(\gamma).
\end{equation}

If $\beta=d-1$, then $\gamma=0$. Given any $\delta\in[0,1]$, the construction of the preceding subsection provides $g\in C^\alpha([0,1],[0,1])$ such that $S_g(0)=\delta$. 
Hence \eqref{product-spectrum} gives $S_f(d-1)=\delta$.

Assume next that $d-1<\beta<d-\alpha$, so that $0<\gamma<1-\alpha$. Let $0\leq\delta\leq1$, choose a compact set $K\subset[0,1]$ with $\dim_HK=\delta$, and choose $\varepsilon>0$ and $c>0$ small enough so that
\[
\Phi(y)=\gamma+c\,\operatorname{dist}(y,K)
\]
takes its values in $(\varepsilon,1-\alpha-\varepsilon)$. By Theorem~\ref{th-main3}, there exists $g\in C^\alpha([0,1],[0,1])$ such that
\[
\mbox{for every }y\in[0,1],\qquad
\dim_HL_g(y)=\Phi(y).
\]
Since $\Phi^{-1}(\gamma)=K$, $ Y_g(\gamma)=K$ and $
S_g(\gamma)=\delta$, 
and finally \eqref{product-spectrum} yields $S_f(\beta)=\delta$.

If $d-\alpha\leq\beta<d$, then $1-\alpha\leq\gamma<1$. Given
\[
0\leq\delta\leq\frac{d-\beta}{\alpha}
=\frac{1-\gamma}{\alpha},
\]
the one-dimensional   construction above, including the critical case $\gamma=1-\alpha$, provides $g\in C^\alpha([0,1],[0,1])$ such that $S_g(\gamma)=\delta$. Equation~\eqref{product-spectrum} then gives $ S_f(\beta)=\delta$. 

Finally, for $\beta=d$, any constant function has a unique non-empty level set equal to $\zu^d$, and therefore $S_f(d)=0$.
This completes the proof of Theorem~\ref{th-main2}.

\section{Prescription of the   level set profile}
\label{sec-prescr-1}
 
The aim of this section is to prove Theorem~\ref{th-main3} and to continuously prescribe the level set profile on a domain where it is possible.
We first prove the result in dimension one. The higher-dimensional case will follow from this construction by a product argument given in Section \ref{sec-prescr-high-dimension}. 
Thus, until the last subsection,
we fix a continuous function
\[
\Phi:[0,1]\to(0,1-\alpha).
\]
By continuity of $\Phi$ and compactness of $[0,1]$, we may also fix $\ep>0$ such that $\Phi([0,1]) \subset (\varepsilon,1-\alpha-\varepsilon)$.

The idea of the proof is again to construct the function $f$ generation by generation.
However, in contrast with the previous construction, the size of the rectangles arising
at each step will now depend on the generation under consideration and their vertical
location.

\sk

We start with a technical lemma used several times in the following.

\begin{lemma}\label{lem-prescription-technical}
Let $\alpha\in(0,1)$ and let
$\widetilde\Phi=(\Phi_j)_{j\in\N}$ be a sequence in
$(\varepsilon,1-\alpha-\varepsilon)$. For $\ell\in\N$, let
$N(\ell,\widetilde\Phi)$ be the smallest integer such that
$ \ds 
\sum_{j=1}^{N(\ell,\widetilde\Phi)}
2^{-\ell\alpha/\Phi_j}\geq1
$. 
There exists $\ell_0\in\N$ such that, for every $\ell\geq\ell_0$ and every
sequence $\widetilde\Phi$ as above,
\[
\sum_{j=1}^{N(\ell,\widetilde\Phi)}
2^{-\ell/\Phi_j}<2^{-\ell-2}.
\]
\end{lemma}

\begin{proof}
Since $\Phi_j>\varepsilon$ for every $j$, the integer
$N(\ell,\widetilde\Phi)$ is well defined. By minimality, $\sum_{j=1}^{N(\ell,\widetilde\Phi)}
2^{-\ell\alpha/\Phi_j}\leq2$. 
Since $\Phi_j<1-\alpha-\ep$, we have
\[
\sum_{j=1}^{N(\ell,\widetilde\Phi)} 2^{-\ell/\Phi_j}
=\sum_{j=1}^{N(\ell,\widetilde\Phi)}
2^{-\ell\alpha/\Phi_j}
2^{-\ell(1-\alpha)/\Phi_j}
\leq 2\cdot
2^{-\ell(1-\alpha)/(1-\alpha-\ep)}.
\]
Since $(1-\alpha)/(1-\alpha-\ep)>1$,
the conclusion follows by taking $\ell_0$ large enough.
\end{proof}

In what follows, we fix an integer $\ell\geq\ell_0$.
\subsection{The first generation}

We start from the root rectangle
\[
\mathcal R_{\emptyset}=[0,1]\times[0,1],
\qquad
I_{\emptyset}=J_{\emptyset}=[0,1],
\qquad
\sigma_{\emptyset}=1.
\]
Call $
\mathcal A_0=\{\emptyset\}
$
. Then, set $y_0=0$ and define recursively, for every $j\geq1$,
\[
y_j=\min\left(y_{j-1}+2^{-\ell\alpha/\Phi(y_{j-1})},1\right).
\]
Let $N_{\emptyset}$ be the smallest integer such that
\[
\sum_{j=0}^{N_{\emptyset}-1}2^{-\ell\alpha/\Phi(y_j)}\geq1.
\]
Then
 $
y_j<1$ for $j<N_{\emptyset}$, and 
$
y_{N_{\emptyset}}=1.
$
For $0\leq j\leq N_{\emptyset}-1$, set
\[
\lambda_j=2^{-\ell/\Phi(y_j)}.
\]
Hence
$
y_{j+1}-y_j=\lambda_j^\alpha
$, 
except possibly for $j=N_{\emptyset}-1$, for which
\begin{equation}
    \label{ineg-last-rectangle}
y_{N_{\emptyset}}-y_{N_{\emptyset}-1}\leq\lambda_{N_{\emptyset}-1}^\alpha.
\end{equation}

We arrange the rectangles in $2^\ell$ blocks, alternatively ascending and descending. To index all the rectangles simultaneously, let
$
0\leq j_1\leq 2^{\ell}N_{\emptyset}-1
$ 
and write uniquely $j_1$ as
\begin{equation}
    \label{decomp-j1}
j_1=k_1N_{\emptyset}+i_1,
\qquad \mbox{ with }  \quad
0\leq k_1\leq2^{\ell}-1 \quad \mbox{ and } \quad
0\leq i_1\leq N_{\emptyset}-1.
\end{equation}
Set $x_0=0$ and define recursively
\[
x_{j_1+1}-x_{j_1}
=
\begin{cases}
\lambda_{i_1}& \mbox{ if } k_1\text{ is even},\\[1mm]
\lambda_{N_{\emptyset}-i_1-1}& \mbox{ if }k_1\text{ is  odd}.
\end{cases}
\]
We then set, using the decomposition \eqref{decomp-j1},
\[
I_{j_1}=[x_{j_1},x_{j_1+1}]
\ \mbox{ and } \ 
J_{j_1}
=
\begin{cases}
[y_{i_1},y_{i_1+1}]& \mbox{ if } k_1\text{ is  even},\\[1mm]
[y_{N_{\emptyset}-i_1-1},y_{N_{\emptyset}-i_1}]& \mbox{ if } k_1\text{ is odd}.
\end{cases}
\]

\begin{figure}[ht!]
\centering


\begin{tikzpicture}[ls base,x=1cm,y=0.75cm]

\draw[ls frame] (0.35,0) rectangle (11.2,8);

\node[left] at (0.35,-0.2) {$0$};
\node[left] at (0.35,8.2) {$1$};
\node[below] at (11.2,-0.2) {$1$};

\foreach \y in {1.3,2.1,4.0,4.6,6.3,6.9}{
    \draw[ls guide] (0.35,\y) -- (11.2,\y);
}

\node[left] at (0.3,1.30) {$y_1$};
\node[left] at (0.3,2.10) {$y_2$};
\node[left] at (0.3,4.00) {$y_3$};


\draw[ls active] (0.35,0.00) rectangle (0.90,1.30);
\draw[ls active] (0.90,1.30) rectangle (1.02,2.10);
\draw[ls active] (1.02,2.10) rectangle (1.67,4.00);
\draw[ls active] (1.67,4.00) rectangle (1.77,4.60);
\draw[ls active] (1.77,4.60) rectangle (2.27,6.30);
\draw[ls active] (2.27,6.30) rectangle (2.38,6.90);
\draw[ls active] (2.38,6.90) rectangle (2.76,8.00);

\draw[ls graph]
(0.35,0.00)
-- (0.90,1.30)
-- (1.02,2.10)
-- (1.67,4.00)
-- (1.77,4.60)
-- (2.27,6.30)
-- (2.38,6.90)
-- (2.76,8.00);


\draw[ls active] (2.76,6.90) rectangle (3.14,8.00);
\draw[ls active] (3.14,6.30) rectangle (3.25,6.90);
\draw[ls active] (3.25,4.60) rectangle (3.75,6.30);
\draw[ls active] (3.75,4.00) rectangle (3.85,4.60);
\draw[ls active] (3.85,2.10) rectangle (4.50,4.00);
\draw[ls active] (4.50,1.30) rectangle (4.62,2.10);
\draw[ls active] (4.62,0.00) rectangle (5.17,1.30);

\draw[ls graph]
(2.76,8.00)
-- (3.14,6.90)
-- (3.25,6.30)
-- (3.75,4.60)
-- (3.85,4.00)
-- (4.50,2.10)
-- (4.62,1.30)
-- (5.17,0.00);


\draw[ls active] (5.17,0.00) rectangle (5.72,1.30);
\draw[ls active] (5.72,1.30) rectangle (5.84,2.10);
\draw[ls active] (5.84,2.10) rectangle (6.49,4.00);
\draw[ls active] (6.49,4.00) rectangle (6.59,4.60);
\draw[ls active] (6.59,4.60) rectangle (7.09,6.30);
\draw[ls active] (7.09,6.30) rectangle (7.20,6.90);
\draw[ls active] (7.20,6.90) rectangle (7.58,8.00);

\draw[ls graph]
(5.17,0.00)
-- (5.72,1.30)
-- (5.84,2.10)
-- (6.49,4.00)
-- (6.59,4.60)
-- (7.09,6.30)
-- (7.20,6.90)
-- (7.58,8.00);


\draw[ls active] (7.58,6.90) rectangle (7.96,8.00);
\draw[ls active] (7.96,6.30) rectangle (8.07,6.90);
\draw[ls active] (8.07,4.60) rectangle (8.57,6.30);
\draw[ls active] (8.57,4.00) rectangle (8.67,4.60);
\draw[ls active] (8.67,2.10) rectangle (9.32,4.00);
\draw[ls active] (9.32,1.30) rectangle (9.44,2.10);
\draw[ls active] (9.44,0.00) rectangle (9.99,1.30);

\draw[ls graph]
(7.58,8.00)
-- (7.96,6.90)
-- (8.07,6.30)
-- (8.57,4.60)
-- (8.67,4.00)
-- (9.32,2.10)
-- (9.44,1.30)
-- (9.99,0.00);

\draw[ls stopping] (9.99,0.00) rectangle (11.2,8.00);
\draw[ls graph] (9.99,0.00) -- (11.2,8.00);
\node[anchor=west] at (11.45,5.15) {Stopping};
\node[anchor=west] at (11.45,4.55) {rectangle};


\draw[ls brace,decoration={brace,amplitude=4pt,mirror}]
(1.02,-0.2) -- (1.67,-0.2)
node[midway,below=4pt] {$2^{-\frac{\ell}{\Phi(y_2)}}$};

\draw[ls guide] (1.02,2.10) -- (1.02,0);
\draw[ls guide] (1.67,2.10) -- (1.67,0);

\draw[ls brace,decoration={brace,amplitude=4pt}]
(-0.5,2.10) -- (-0.5,4.00)
node[midway,left=4pt] {$2^{-\frac{\ell\alpha}{\Phi(y_2)}}$};

\end{tikzpicture}

\caption{Illustration of the construction with variable-size rectangles, with $\ell=2$. The size of each rectangle depends on its vertical position, and the slope of $f_1$ inside it depends on $\Phi$. The picture is distorted since the last interval is in fact larger than $1/2$.}
\label{fig:variable-vertical-blocks-nonconstant}
\end{figure}
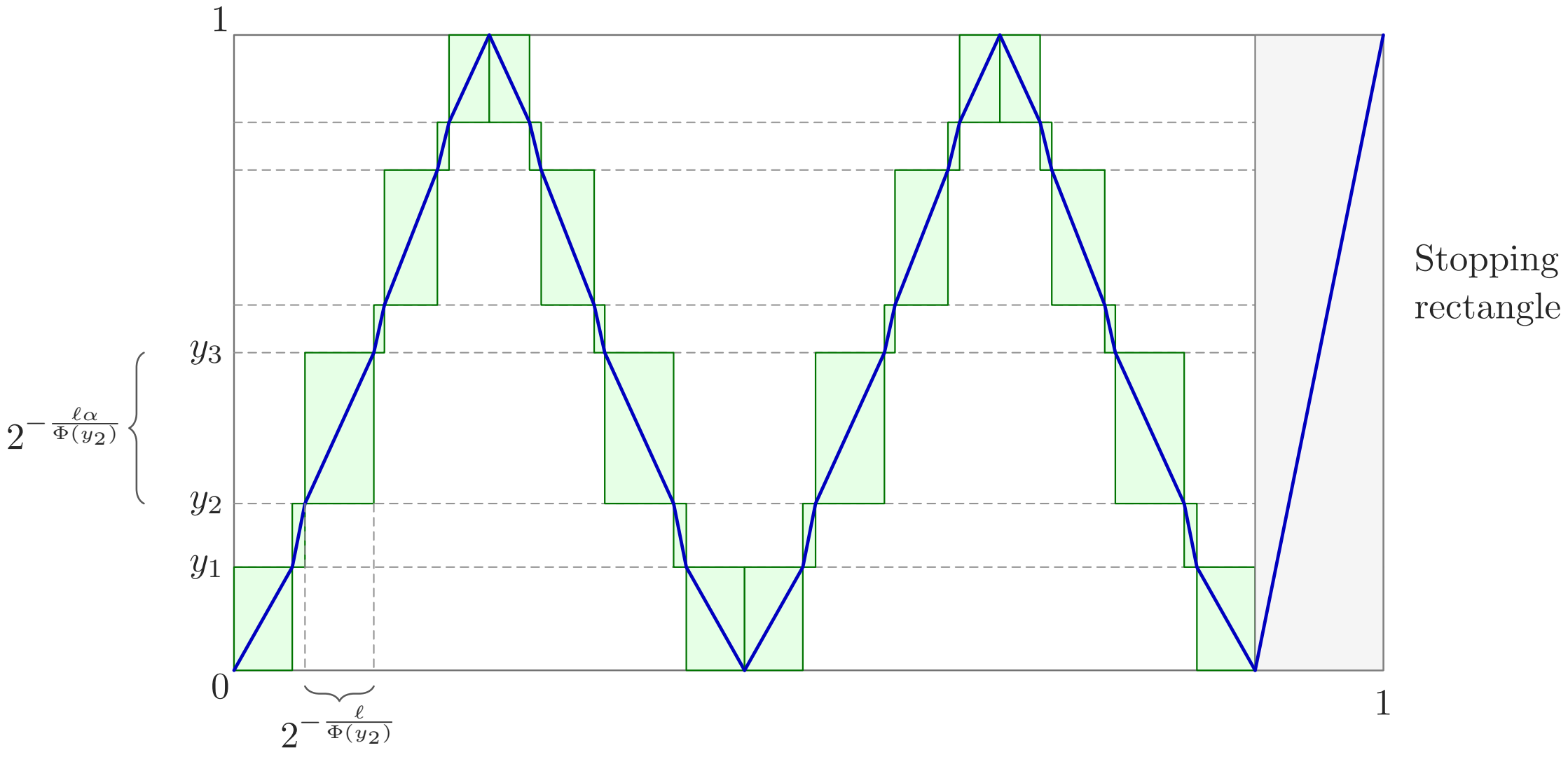

The rectangles of the first generation are
\[
\mathcal R_{j_1}=I_{j_1}\times J_{j_1},
\qquad
0\leq j_1\leq2^{\ell}N_{\emptyset}-1.
\]
As in Section~\ref{sec-optimalite}, they will be called the active rectangles of generation one. We set
\[
\mathcal A_1=\{0,\ldots,2^\ell N_{\emptyset}-1\}.
\]
For $j_1=k_1N_{\emptyset}+i_1$ as in \eqref{decomp-j1}, we also set
\[
\sigma_{j_1}=(-1)^{k_1}.
\]
Thus $\sigma_{j_1}=1$ (resp. -1) for an ascending (resp. descending) rectangle. By
construction,
\[
|J_{j_1}|= |I_{j_1}|^\alpha,
\]
  except for the highest rectangle corresponding to the vertical
interval $[y_{N_{\emptyset}-1},1]$ in each block, where, because of \eqref{ineg-last-rectangle}, $ |J_{j_1}|\leq |I_{j_1}|^\alpha$.

Observe that when $k_1$ is even, the rectangles are arranged in an increasing manner, while they are decreasing when $k_1$ is odd.
Every ascending or descending block (i.e., the rectangles $\mathcal R_j$, $k_1N_{\emptyset}\leq j\leq k_1N_{\emptyset}+N_{\emptyset}-1$, for a fixed $k_1$) has horizontal length
\[
S_{\emptyset}=\sum_{j=0}^{N_{\emptyset}-1}\lambda_j
=
\sum_{j=0}^{N_{\emptyset}-1}2^{-\ell/\Phi(y_j)}.
\]
The active part ends at $ 
x_{2^{\ell}N_{\emptyset}}
=
2^{\ell}S_{\emptyset}.
$ 
Applying Lemma~\ref{lem-prescription-technical} to the sequence
$\widetilde\Phi=(\Phi(y_{j-1}))_{j\geq1}$, we have
$N_{\emptyset}=N(\ell,\widetilde\Phi)$ and therefore
\[
S_{\emptyset}=\sum_{j=0}^{N_{\emptyset}-1}2^{-\ell/\Phi(y_j)}<2^{-\ell-2}.
\]
Hence
$
2^{\ell}S_{\emptyset}<\frac14,
$
which in particular implies that  
$
x_{2^{\ell}N_{\emptyset}}<\frac14.
$

We now define $f_1$.  On every active interval $I_{j_1}$, with
$j_1=k_1N_{\emptyset}+i_1$, the function $f_1$ is affine and satisfies
\[
\begin{cases}
f_1(x_{j_1})=y_{i_1},\quad
f_1(x_{j_1+1})=y_{i_1+1},
& \mbox{ if } k_1\text{ is  even},\\[1mm]
f_1(x_{j_1})=y_{N_{\emptyset}-i_1},\quad
f_1(x_{j_1+1})=y_{N_{\emptyset}-i_1-1},
& \mbox{ if } k_1\text{ is odd}.
\end{cases}
\]
Thus the graph successively crosses $2^{\ell-1}$ times from $0$ to $1$
and $2^{\ell-1}$ times from $1$ to $0$, and after the last descending
block, 
$ 
f_1\big(x_{2^{\ell}N_{\emptyset}}\big)=0,
$ 
see Figure \ref{fig:variable-vertical-blocks-nonconstant} for an illustration of $f_1$. 

Finally, set
\[
I_{\emptyset,*}=
[x_{2^{\ell}N_{\emptyset}},1]
\ \mbox{ and } \ 
\mathcal R_{\emptyset,*}=I_{\emptyset,*}\times[0,1].
\]
On $I_{\emptyset,*}$, we define $f_1$ as the affine function satisfying
$f_1\big(x_{2^{\ell}N_{\emptyset}}\big)=0$ and  $
f_1(1)=1$.

As in Section~\ref{sec-optimalite}, the interval $I_{\emptyset,*}$ and the rectangle $\mathcal R_{\emptyset,*}$ will be called respectively the stopping interval and the stopping rectangle of the first generation. Stopping intervals will not be refined at later generations.

\subsection{The iterative construction}
We use the terminology of active and stopping rectangles as in
Section~\ref{sec-optimalite}. However, in the present construction the
refinement inside an active rectangle is not an affine copy of a fixed
pattern: the sizes of the new rectangles depend on the values of $\Phi$
on the vertical interval of the parent rectangle.

We first describe the second generation in detail. Fix
$j_1\in\mathcal A_1$ and write
\[
\mathcal R_{j_1}=I_{j_1}\times J_{j_1},
\qquad
I_{j_1}=[A_{j_1},B_{j_1}],
\qquad\mbox{ and } \qquad
J_{j_1}=[a_{j_1},b_{j_1}].
\]


Recall that, by the construction of the first generation,
\begin{equation}
\label{ineq-parent-rectangle}
|J_{j_1}| \leq |I_{j_1}|^\alpha.
\end{equation}
The inequality can be strict only when $J_{j_1}$ is  the last vertical interval of a block.

We subdivide $J_{j_1}$ from bottom to top. Set
$
y_{j_1,0}=a_{j_1}
$
and define recursively, for $i\geq0$,
\[
y_{j_1,i+1}
=
\min\left(
 y_{j_1,i}
 +|J_{j_1}| 2^{-\ell\alpha/\Phi(y_{j_1,i})},
 b_{j_1}
\right).
\]
Let $N_{j_1}$ be the smallest integer such that
$ 
\sum_{i=0}^{N_{j_1}-1}
2^{-\ell\alpha/\Phi(y_{j_1,i})}\geq 1
$. 
For $0\leq i\leq N_{j_1}-1$, set
\[
\lambda_{j_1,i}
=
|I_{j_1}|2^{-\ell/\Phi(y_{j_1,i})}.
\]
By \eqref{ineq-parent-rectangle}, one has
\begin{equation}
\label{ineq-last-child-second}
y_{j_1,i+1}-y_{j_1,i}
\leq
|J_{j_1}|2^{-\ell\alpha/\Phi(y_{j_1,i})}
\leq \lambda_{j_1,i}^\alpha.
\end{equation}
The first inequality can be strict for the last vertical interval, and the second one can be strict when the parent rectangle is itself truncated.

We now index simultaneously all the active rectangles constructed inside
$\mathcal R_{j_1}$. For $ 0\leq j_2\leq2^\ell N_{j_1}-1 $,
write it uniquely as
\begin{equation}
    \label{decomp-j2}
j_2=k_2N_{j_1}+i_2,
\qquad
0\leq k_2\leq2^\ell-1,
\qquad\mbox{ and } \qquad 
0\leq i_2\leq N_{j_1}-1.
\end{equation}
The orientation of the corresponding rectangle is
\begin{equation}
\label{def-orientation-second}
\sigma_{j_1,j_2}=\sigma_{j_1}(-1)^{k_2}.
\end{equation}
Thus, if $\sigma_{j_1}=1$, the first block is ascending, while if
$\sigma_{j_1}=-1$, the first block is descending.

Set $x_{j_1,0}=A_{j_1}$ and define recursively
\[
x_{j_1,j_2+1}-x_{j_1,j_2}
=
\begin{cases}
\lambda_{j_1,i_2} & \mbox{ if } \sigma_{j_1,j_2}=1,\\[1mm]
\lambda_{j_1,N_{j_1}-i_2-1} &\mbox{ if }\sigma_{j_1,j_2}=-1.
\end{cases}
\]
We set
\[
I_{j_1,j_2}=[x_{j_1,j_2},x_{j_1,j_2+1}]
\ \mbox{ and } \ 
J_{j_1,j_2}
=
\begin{cases}
[y_{j_1,i_2},y_{j_1,i_2+1}] &\mbox{ if }\sigma_{j_1,j_2}=1,\\[1mm]
[y_{j_1,N_{j_1}-i_2-1},y_{j_1,N_{j_1}-i_2}] 
&\mbox{ if }\sigma_{j_1,j_2}=-1.
\end{cases}
\]
Finally,
\[
\mathcal R_{j_1,j_2}=I_{j_1,j_2}\times J_{j_1,j_2}.
\]
These are the active rectangles of generation two contained in
$\mathcal R_{j_1}$. By construction,
\begin{equation}
\label{ineq-active-second}
|J_{j_1,j_2}|\leq |I_{j_1,j_2}|^\alpha.
\end{equation}
Again, equality holds when the parent rectangle satisfies
$|J_{j_1}|=|I_{j_1}|^\alpha$ and the corresponding vertical interval is not
truncated.

After performing this construction in every active rectangle of generation one, we define
\[
\mathcal A_2=
\left\{
(j_1,j_2):
 j_1\in\mathcal A_1,
 \ 0\leq j_2\leq 2^\ell N_{j_1}-1
\right\}.
\]
Thus the active rectangles of generation 2 are exactly the 
$\mathcal R_{j_1,j_2}$ with $(j_1,j_2)\in\mathcal A_2$. Let
\[
S_{j_1}
=
\sum_{i=0}^{N_{j_1}-1}\lambda_{j_1,i}
=
|I_{j_1}|
\sum_{i=0}^{N_{j_1}-1}2^{-\ell/\Phi(y_{j_1,i})}.
\]
Applying Lemma~\ref{lem-prescription-technical} to the sequence
$(\Phi(y_{j_1,i}))_{0\leq i<N_{j_1}}$ gives $ S_{j_1}<|I_{j_1}|2^{-\ell-2}$. 
Since there are $2^\ell$ alternating blocks of length $S_{j_1}$ inside $\mathcal R_{j_1}$, the total horizontal length
occupied by the active rectangles inside $\mathcal R_{j_1}$ satisfies
\begin{equation}
\label{ineq-active-length-second}
x_{j_1,2^\ell N_{j_1}}-A_{j_1}
=2^\ell S_{j_1}
<\frac14|I_{j_1}|.
\end{equation}
In particular, the remaining interval $  I_{j_1,*}
=
[x_{j_1,2^\ell N_{j_1}},B_{j_1}]$ 
has length at least $3|I_{j_1}|/4$, and is referred to as the stopping interval, together with the corresponding stopping rectangle
\[
\mathcal R_{j_1,*}=I_{j_1,*}\times J_{j_1}.
\]

We now define $f_2$ inside $I_{j_1}$. On each active interval
$I_{j_1,j_2}$, the function is affine and its orientation is
$\sigma_{j_1,j_2}$. Since $2^\ell$ is even, after the last active block
the graph returns to the level from which the first block started. On the
stopping interval $I_{j_1,*}$,   $f_2$ is the affine function
joining the last point of the active construction to the right endpoint of
the graph of $f_1$ on $I_{j_1}$. More explicitly,
\[
\begin{cases}
f_2(x_{j_1,2^\ell N_{j_1}})=a_{j_1},\quad
f_2(B_{j_1})=b_{j_1},&\mbox{ when  }\sigma_{j_1}=1,\\[1mm]
f_2(x_{j_1,2^\ell N_{j_1}})=b_{j_1},\quad
f_2(B_{j_1})=a_{j_1},&\mbox{ when }\sigma_{j_1}=-1.
\end{cases}
\]
We perform this construction in every active rectangle of generation one,
and leave $f_1$ unchanged on the stopping interval $I_{\emptyset,*}$. The resulting
function $f_2$ is continuous and piecewise affine. As in
Section~\ref{sec-optimalite}, stopping intervals will not be refined at
later generations.

\medskip

We now describe more quickly the general step. Suppose that $f_p$, the admissible index set
$\mathcal A_p$, and all active  and stopping rectangles of generation $p$ have been constructed. Let
\[
\mathbf j=(j_1,\ldots,j_p)\in\mathcal A_p
\]
and write
\[
\mathcal R_{\mathbf j}
=
I_{\mathbf j}\times J_{\mathbf j},
\qquad
I_{\mathbf j}=[A_{\mathbf j},B_{\mathbf j}],
\qquad
J_{\mathbf j}=[a_{\mathbf j},b_{\mathbf j}].
\]
Let $\sigma_{\mathbf j}\in\{-1,1\}$ be the orientation of the affine graph of $f_p$ inside this rectangle. By construction,
\begin{equation}
\label{ineq-parent-general}
|J_{\mathbf j}|\leq |I_{\mathbf j}|^\alpha.
\end{equation}
Set  
$y_{\mathbf j,0}=a_{\mathbf j}$, and define recursively
\[
y_{\mathbf j,i+1}
=
\min\left(
 y_{\mathbf j,i}
 +|J_{\mathbf j}| 2^{-\ell\alpha/\Phi(y_{\mathbf j,i})},
 b_{\mathbf j}
\right).
\]
Let $N_{\mathbf j}$ be the smallest integer such that
$  \sum_{i=0}^{N_{\mathbf j}-1} 2^{-\ell\alpha/\Phi(y_{\mathbf j,i})}\geq 1 $,
and set
\[
\lambda_{\mathbf j,i}
=
|I_{\mathbf j}|2^{-\ell/\Phi(y_{\mathbf j,i})}, \ 
\mbox{ for every }
0\leq i\leq N_{\mathbf j}-1.
\]
As before, using \eqref{ineq-parent-general},
\begin{equation}
\label{ineq-last-child-general}
y_{\mathbf j,i+1}-y_{\mathbf j,i}
\leq
|J_{\mathbf j}|2^{-\ell\alpha/\Phi(y_{\mathbf j,i})}
\leq\lambda_{\mathbf j,i}^\alpha.
\end{equation}

For every
$
0\leq j_{p+1}\leq2^\ell N_{\mathbf j}-1
$,
write uniquely
\begin{equation}
    \label{decomp-jp}
j_{p+1}=k_{p+1}N_{\mathbf j}+i_{p+1},
\qquad
0\leq k_{p+1}\leq2^\ell-1,
\qquad
0\leq i_{p+1}\leq N_{\mathbf j}-1,
\end{equation}
and define
\begin{equation}
\label{def-orientation-general}
\sigma_{\mathbf j,j_{p+1}}
=
\sigma_{\mathbf j}(-1)^{k_{p+1}}.
\end{equation}
Starting from $x_{\mathbf j,0}=A_{\mathbf j}$, set
\[
x_{\mathbf j,j_{p+1}+1}-x_{\mathbf j,j_{p+1}}
=
\begin{cases}
\lambda_{\mathbf j,i_{p+1}},&\sigma_{\mathbf j,j_{p+1}}=1,\\[1mm]
\lambda_{\mathbf j,N_{\mathbf j}-i_{p+1}-1},&\sigma_{\mathbf j,j_{p+1}}=-1.
\end{cases}
\]
Then
\[
I_{\mathbf j,j_{p+1}}
=[x_{\mathbf j,j_{p+1}},x_{\mathbf j,j_{p+1}+1}],
\ \mbox{  and }
\
J_{\mathbf j,j_{p+1}}
=
\begin{cases}
[y_{\mathbf j,i_{p+1}},y_{\mathbf j,i_{p+1}+1}]
&\mbox{  if } \sigma_{\mathbf j,j_{p+1}}=1,\\[1mm]
[y_{\mathbf j,N_{\mathbf j}-i_{p+1}-1},
 y_{\mathbf j,N_{\mathbf j}-i_{p+1}}]
&\mbox{  if }\sigma_{\mathbf j,j_{p+1}}=-1.
\end{cases}
\]
The active descendants of $\mathcal R_{\mathbf j}$ at generation $p+1$ are 
$ \mathcal R_{\mathbf j,j_{p+1}}
=I_{\mathbf j,j_{p+1}}\times J_{\mathbf j,j_{p+1}}$, and
\begin{equation}
\label{ineq-active-general}
|J_{\mathbf j,j_{p+1}}|
\leq
|I_{\mathbf j,j_{p+1}}|^\alpha.
\end{equation}

The admissible indices of generation $p+1$ are therefore
\[
\mathcal A_{p+1}
=
\left\{
(\mathbf j,j_{p+1}):
\mathbf j\in\mathcal A_p,
\quad
0\leq j_{p+1}\leq2^\ell N_{\mathbf j}-1
\right\}.
\]
As above, if $ S_{\mathbf j}
=
\sum_{i=0}^{N_{\mathbf j}-1}\lambda_{\mathbf j,i}$, 
then Lemma~\ref{lem-prescription-technical} gives
$
S_{\mathbf j}
<|I_{\mathbf j}|2^{-\ell-2}
$,
  hence
\begin{equation}
\label{ineq-active-length-general}
2^\ell S_{\mathbf j}
<\frac14|I_{\mathbf j}|.
\end{equation}
So, the stopping interval
$
I_{\mathbf j,*}
=
[x_{\mathbf j,2^\ell N_{\mathbf j}},B_{\mathbf j}]
$
has length  $\geq 3|I_{\mathbf j}|/4$, and we set
$
\mathcal R_{\mathbf j,*}=I_{\mathbf j,*}\times J_{\mathbf j}.
$

On each active interval $I_{\mathbf j,j_{p+1}}$, the function $f_{p+1}$ is affine with orientation $\sigma_{\mathbf j,j_{p+1}}$. On $I_{\mathbf j,*}$, it is affine and joins the end of the active construction to the right endpoint of the affine graph of $f_p$ on $I_{\mathbf j}$. Outside the active intervals of generation $p$, we set
$
f_{p+1}=f_p.
$

Since the new graph has the same two endpoints as the graph of $f_p$ inside every active interval of generation $p$, the function $f_{p+1}$ is continuous. Observe that the estimates \eqref{ineq-active-general} and \eqref{ineq-active-length-general} are uniform  with respect to $p$ and the rectangles $\mathcal{R}_{\bf j}$ with ${\bf j}\in \mathcal{A}_p$.

\subsection{Convergence  and regularity of the limit function} 

We settle the convergence of the sequence $(f_p)_{p\geq 1}$. 

\begin{proposition}\label{lem-convergence-prescription}
The sequence $(f_p)_{p\geq1}$ converges uniformly to a function
$f\in C^\alpha([0,1],[0,1])$.
\end{proposition}

\begin{proof}
We set
\[
\rho=2^{-\ell\alpha/(1-\alpha-\varepsilon)}<1.
\]
Consider an active rectangle
$
\mathcal R_{\mathbf j}=I_{\mathbf j}\times J_{\mathbf j}
$
of generation $p$. By construction, each active rectangle of generation
$p+1$ contained in $\mathcal R_{\mathbf j}$ has vertical height at most
$\rho |J_{\mathbf j}|$. It follows that every active rectangle of generation
$p$ has vertical height at most $\rho^p$.

If $x$ belongs to a stopping interval of generation at most $p$, then
$f_q(x)=f_p(x)$ for every $q\geq p$. Otherwise $x$ belongs to an active
interval of generation $p$, and $f_p(x)$ and $f_q(x)$, $q\geq p$, belong to
the same vertical interval, of length at most $\rho^p$. Hence
$
\|f_q-f_p\|_\infty\leq \rho^p.
$
Since $\rho<1$, the Cauchy sequence $(f_p)_{p\geq1}$  
converges uniformly to a continuous function $f$.

We now prove that $f$ is $C^\alpha$.  
A key property is that since $\Phi\geq\varepsilon$, one has
$
2^{-\ell\alpha/\Phi(y)}\geq 2^{-\ell\alpha/\varepsilon}.
$
Consequently, for every active rectangle $\mathcal{R}_{\mathbf j}$,
\[
N_{\mathbf j}\leq N_*:=\left\lfloor 2^{\ell\alpha/\varepsilon}\right\rfloor+1.
\]
Thus each refinement contains at most
$
M_*:=2^\ell N_*+1
$
affine pieces, including the stopping interval.

We start with a uniform regularity for $f_p$ inside a rectangle of generation $p$.

\begin{lemma}
\label{lem-fp-unif}
 There is a
constant $C_*>0$, independent of $p$ and of $\mathbf j  \in \mathcal{A}_p$, such that
\begin{equation}\label{uniform-one-step-pattern}
\mbox{ for every $x,y\in I_{\mathbf j}$, } \ \ |f_{p+1}(x)-f_{p+1}(y)|
\leq C_*|x-y|^\alpha.
\end{equation}
\end{lemma}
\begin{proof}
Let $I_{\mathbf j}$ be an active interval of generation $p$. 

On every active
child $I_{\mathbf j,j_{p+1}}$, by \eqref{ineq-active-general}, the vertical
oscillation is at most $|I_{\mathbf j,j_{p+1}}|^\alpha$. Hence the affine
piece of $f_{p+1}$ has slope  less than $|I_{\mathbf j,j_{p+1}}|^{\alpha-1}|$. If $x,y\in I_{\mathbf j,j_{p+1}}$, one has
\begin{equation}
    \label{maj-hoder-affine} |f_{p+1}(x)-f_{p+1}(y)| \leq |I_{\mathbf j,j_{p+1}}|^{\alpha-1}||x-y|  \leq |x-y|^\alpha,
\end{equation} 
since $\alpha<1$ and $|x-y|\leq |I_{\mathbf j,j_{p+1}}|$.

Similarly, on the stopping interval $I_{\mathbf{j},*}$, whose length is at least $3|I_{\mathbf j}|/4$, the vertical
oscillation is at most $|I_{\mathbf j}|^\alpha$. Its slope is therefore at most
$
\frac43 |I_{\mathbf j}|^{\alpha-1}$, and the same argument as above yields \eqref{maj-hoder-affine} for $x,y\in I_{\mathbf{j},*}$, with an additional uniform constant. 

Finally, for $x,y\in I_{\mathbf{j}}$, we partition $[x,y]$ into a finite union of sub-intervals, each being included in one of the active or stopping subintervals of $I_{\mathbf{j}}$ (there are  at most $M_*$ of them). Summing all contributions for which \eqref{maj-hoder-affine} holds, one gets the result.
\end{proof}

We next prove a uniform estimate near the endpoints of active intervals. The proof is similar to that of  Lemma~\ref{lem-convergence-section3}, we give only the main arguments. 

\begin{lemma}
    \label{lem-edges-uniform}
   For every endpoint $e$ of an active interval $I_{\mathbf j}$ 
and every $x \in I_{\mathbf j}$,
\begin{equation}\label{endpoint-holder-prescription}
|f(x)-f(e)|\leq C_0|x-e|^\alpha,
\end{equation}
with a constant $C_0$ independent of the generation of $I_{\mathbf j}$.
\end{lemma}
\begin{proof}
Let
$I_{\mathbf j}=[A_{\mathbf j},B_{\mathbf j}]$ be an active interval of generation $p$. Assume  $f_p$ is increasing on~$I$.  

Suppose first that $e=B_{\mathbf j}$. By \eqref{ineq-active-length-general},
the active part of the next refinement is contained in an interval of
length less than $|I_{\mathbf j} |/4$ starting from $A_{\mathbf j}$. Thus, if $x$ belongs
to this active part, one has $ |x-e|\geq \frac34 |I_{\mathbf j}|$. 
Since $f(x)$ and $f(e)$ belong to the vertical interval of
$\mathcal R_{\mathbf j}$, whose height is at most $|I_{\mathbf j}|^\alpha$, we deduce that 
\[
|f(x)-f(e)|
\leq |I_{\mathbf j}|^\alpha
\leq \left(4/3\right)^\alpha |x-e|^\alpha.
\]
If $x$ belongs to the stopping subinterval of $I_{\mathbf j}$,   the same estimate, with another
uniform constant, follows from the affine definition on this interval.

Suppose now that $e=A_{\mathbf j}$ and $x\neq e$. Set $
c_*=2^{-\ell/\varepsilon}>0$ and $\theta=2^{-\ell/(1-\alpha-\varepsilon)}<1.
$
Every active subinterval  $I_{\mathbf j,i}$     has width between
$c_*|I_{\mathbf j}|$ and $\theta |I_{\mathbf j}|$. Consider the nested sequence of leftmost active
intervals $(I_{j_1,...j_n,...}(e))_{n\in \N}$ containing $e$. Since
$|I_{j_1,...j_n, j_{n+1}}(e)|\leq\theta |I_{j_1,...j_n }(e)|$,   $|I_{j_1,...j_n }(e)|\to0$ when $n$ tends to infinity.  Choose the first $q>p$ such that
\[
|I_{j_1,...j_q }(e)|\leq |x-e|.
\]
Then $|x-e|<|I_{j_1,...j_q{q-1} }(e)|$, while
$ 
|I_{j_1,...j_q }(e)|\geq c_*|I_{j_1,...j_{q-1} }(e)| 
 $.
Therefore $ |x-e|\geq c_*|I_{j_1,...j_{q-1} }(e)|$. Both $x$ and $e$ belong to the common active interval of generation $q-1$,
and their final values belong to its vertical interval, whose height is at
most $|I_{j_1,...j_{q-1} }(e)| ^\alpha$. Hence
\[
|f(x)-f(e)|
\leq |I_{j_1,...j_{q-1} }(e)| ^\alpha
\leq c_*^{-\alpha}|x-e|^\alpha.
\]
We have therefore proved that, for every endpoint $e$ of an active interval
and every $x$ in this interval,
\eqref{endpoint-holder-prescription} holds
with a constant $C_0$ independent of the generation. The same 
holds inside a stopping interval, by the affinity of $f$ and the uniformity of the above estimates. 
\end{proof}

We can now prove the global estimate, copying exactly the same argument as in Section  \ref{sec-prescr-holder}. Let $x<x'$. If the two points belong
to the same stopping interval, the estimate follows directly from the affinity of $f$ in it.  Otherwise, choose an active interval
$I_{\mathbf j}$ of maximal generation containing both points; if they are
already separated at the first generation, take $I_{\emptyset}=[0,1]$.
At the next refinement, $x$ and $x'$ belong to distinct subintervals.
Let $e$ be the right endpoint of the interval containing $x$ and $e'$ the left
endpoint of the one containing $x'$. Then
$ 
x\leq e\leq e'\leq x'.
$ 
The values at $e$ and $e'$ are not modified at later generations. Hence,
by \eqref{uniform-one-step-pattern},
\[
|f(e)-f(e')|
\leq C_*|e-e'|^\alpha.
\]
Using \eqref{endpoint-holder-prescription} on the two other intervals and the
triangle inequality, we obtain
\[
|f(x)-f(x')|
\leq C_1|x-x'|^\alpha,
\]
with a constant $C_1$ independent of $x$ and $x'$. Thus
$f\in C^\alpha([0,1],[0,1])$.
\end{proof}

\subsection{Dimension of the level sets of $f$}

  In contrast with
Section~\ref{sec-optimalite}, there is no vertical Cantor set to consider
here: every level $y\in[0,1]$ is preserved throughout the construction. We
only have to compute the dimension of the corresponding horizontal
construction.

For convenience, set $y_{\emptyset,i}=y_i$ for the subdivision points of
the first generation, and define
\begin{equation}\label{def-boundary-levels-prescription}
\mathcal D
=
\bigcup_{p\geq0}\ \bigcup_{\mathbf j\in\mathcal A_p}
\{y_{\mathbf j,i}:0\leq i\leq N_{\mathbf j}\}.
\end{equation}
The set $\mathcal D$ is countable. We first consider a level
$y\notin\mathcal D$.

\begin{lemma}
    For every $y\in \zu\setminus \mathcal{D}$, $\dim_HL_f(y)=\Phi(y)$.
\end{lemma}
\begin{proof}At every generation there is a unique vertical subinterval containing $y$.
Let
\[
J_p(y)=[z_p(y),z'_p(y)]
\]
be this interval at generation $p$. Since its length is at most $\rho^p$,
$ 
\lim_{p\to+\infty}z_p(y)= y
$, uniformly in $y$.
Inside every active rectangle intersecting the level $y$, each of the
$2^\ell$ alternating blocks contains exactly one active descendant which
also intersects this level. Hence, at generation $p$, there are exactly $  2^{p \ell} $ active horizontal intervals associated with $y$. By the definition of the
horizontal lengths, all these intervals have the same length
\begin{equation}\label{length-level-prescription}
\Lambda_p(y) = 2^{-\ell\sum_{r=1}^p 1/\Phi(z_r(y))}.
\end{equation}
Let $\mathcal I_p(y)$ denote this family of intervals and set
\[
K_y
=
\bigcap_{p\geq1}
\bigcup_{I\in\mathcal I_p(y)}I.
\]
The interiors of the basic intervals defining $K_y$ are disjoint; adjacent intervals may
meet at endpoints. As in the proof of Lemma~\ref{lem-dim-Ky}, the usual
Moran computation gives
\[
\dim_HK_y
=
\lim_{p\to\infty}
\frac{\log 2^{\ell p}}{-\log \Lambda_p(y)}
=
\lim_{p\to\infty}
\frac{p}{\displaystyle\sum_{r=1}^p1/\Phi(z_r(y))}.
\]
By continuity of $\Phi$, $  \Phi(z_p(y)) \longrightarrow_{p\to+\infty} {\Phi(y)}, $ 
and therefore, by Ces\`aro convergence,
\[
\frac1p\sum_{r=1}^p\frac1{\Phi(z_r(y))}
\longrightarrow\frac1{\Phi(y)}.
\]
Consequently,
\begin{equation}\label{dim-Ky-prescription}
\dim_HK_y=\Phi(y).
\end{equation}

It remains to compare $K_y$ with the whole level set $L_f(y)$. A point which enters
a stopping interval at some finite generation is never modified afterwards,
and $f$ is strictly monotone on each stopping interval. Since there are only
countably many stopping intervals, the set
\[
E_y=\{x\in L_f(y):x\text{ enters a stopping interval at a finite generation}\}
\]
is countable. If $x\in K_y$, then $x$ belongs at every generation to an
active rectangle whose vertical interval contains $y$; the lengths of these
vertical intervals tend to zero, and therefore $f(x)=y$. Conversely, if
$x\in L_f(y)\setminus E_y$, then $x$ remains active at every generation, and
since $y\notin\mathcal D$ the corresponding vertical interval is unique.
Thus $x\in K_y$. Hence
 $ 
L_f(y)=K_y\cup E_y,
 $ 
and \eqref{dim-Ky-prescription} concludes the proof.
\end{proof}
We now settle separately the countable family of boundary levels.

\begin{lemma}\label{lem-boundary-levels-prescription}
For every $y\in\mathcal D$,
$ 
\dim_HL_f(y)=\Phi(y)
$  holds as well.
\end{lemma}

\begin{proof}
Fix $y\in\mathcal D$. The only difference with the preceding argument is
that, at the first generation where $y$ is an interior subdivision point,
two consecutive vertical intervals may contain $y$. This creates at most
two vertical continuations. From the next generation on, $y$ is an endpoint
of the corresponding vertical interval in each continuation, so no new
vertical bifurcation occurs. If $y=0$ or $y=1$, there is only one
continuation from the beginning.

Consequently, up to the countable set of points which enter stopping
intervals, $L_f(y)$ is the union of at most two horizontal constructions of
the same type as $K_y$. For each of them, if $z_r(y)$ denotes the subdivision
point used at generation $r$, then $z_r(y)\to y$, and the horizontal lengths
are again given, up to a finite initial factor, by
\[
2^{-\ell\sum_{r=1}^p1/\Phi(z_r(y))}.
\]
The same Ces\`aro argument as above therefore gives dimension $\Phi(y)$ for
each non-empty continuation. A finite union does not change this value, and
adding the countable set of stopping points does not change it either.
Hence $ \dim_HL_f(y)=\Phi(y)$. 
\end{proof}
 
\subsection{The higher-dimensional case}
\label{sec-prescr-high-dimension}

Assume that the one-dimensional case has been proved. Let
$ 
\Phi_d:[0,1]\to (d-1,d-\alpha)
$ 
be continuous and set
$ 
\Phi(y)=\Phi_d(y)-(d-1).
$ 
By the one-dimensional case, there is $g\in C^\alpha([0,1],[0,1])$ such that
$ 
\dim_H L_g(y)=\Phi(y)$, for every $y\in[0,1]
$.
Setting 
$ 
f(x_1,\dots,x_d)=g(x_1) 
$, 
we have
$ 
L_f(y)=L_g(y)\times[0,1]^{d-1}.
$ 
Therefore
\[
\dim_H L_f(y)=\dim_H L_g(y)+d-1=\Phi_d(y).
\]

\section{Prescription of dimension of level sets on Cantor sets}
\label{sec-prescr-cantor}

We start with a construction in dimension 1, and extend it in higher dimensions later in the section.

\subsection{A renewal condition on a Cantor set}
The construction in this section requires a uniform control on the
number of subintervals of an interval which intersect the future prescribed set of
levels.  We isolate this local property before stating the result. For every $m \geq 0 $, we denote by  $\mathcal D_m$
the family of closed dyadic intervals of length $2^{-m}$.

\begin{definition}\label{def-uniform-renewal}
Let $K\subset[0,1]$ be a non-empty compact set.  Set
\[
\mathcal F_m(K)=\{D\in\mathcal D_m:D\cap K\neq\emptyset\}.
\]
The intervals in $\mathcal F_m(K)$ will be called $v$-active (for {\em vertical active}) intervals
of generation $m$. For $m\geq0$, $D\in\mathcal F_m(K)$ and $j\geq1$, define
\[
\mathcal C_j^K(D)=\{D'\in\mathcal D_{m+j}:D'\subset D,
                    \ D'\cap K\neq\emptyset\}.
\]
When the compact $K$ is fixed, we simply write $\mathcal C_j(D)$
instead of $\mathcal C_j^K(D)$. We say that $K$ has the
\emph{uniform renewal property (URP) with exponent $s\geq0$}
if there is a constant $C_K\geq1$ such that for every $m\geq0$, $j\geq1$ and $D\in\mathcal F_m(K)$,
\begin{equation}\label{eq-uniform-renewal}
\#\mathcal C_j^K(D)\leq C_K 2^{js}.
\end{equation}
\end{definition}

Every non-empty compact subset $E\subset K$ satisfies the URP with
the same exponent and constant, since
$\mathcal C_j^E(D)\subset\mathcal C_j^K(D)$. The URP is an equivalent
dyadic formulation of the Assouad dimension. We recall this
almost tautological equivalence for clarity.

\begin{lemma}\label{lem-assouad-renewal}
For every non-empty compact set $E\subset[0,1]$,
\begin{equation}\label{eq-assouad-renewal}
\dim_A E=\inf\{s\geq0:\ E \text{ has the URP with exponent }s\}.
\end{equation}

\end{lemma}
\begin{proof}
Recall that $\dim_A E$ is the infimum of the $s$'s for which there
is $C>0$ such that
\[
\mbox{for every }y\in E,\ 0<r<R\leq1,\qquad
N_r(E\cap B(y,R))\leq C(R/r)^s,
\]
where $N_r(A)$ denotes the number of intervals of length $r$ needed
to cover $A$. If this estimate holds and $D\in\mathcal F_m(E)$,
choose $y\in E\cap D$ and put $R=|D|$, $r=2^{-j}|D|$.
All the descendants in $\mathcal C_j^E(D)$ lie in
$\overline B(y,R)$, and an interval of length $r$ meets at most
three dyadic intervals of the same length. Hence
$\#\mathcal C_j^E(D)\leq3C2^{js}$.

Conversely, suppose that $E$ has the URP with exponent $s$.
For $y\in E$ and $0<r<R\leq1$, choose $m,j$ such that
$R\leq2^{-m}<2R$ and
$2^{-(m+j)}\leq r<2^{-(m+j-1)}$. The interval $B(y,R)$ meets at
most four intervals of $\mathcal D_m$. Applying the URP in each of
them yields
\[
N_r(E\cap B(y,R))\leq4C_E2^{js}\leq C'(R/r)^s.
\]
Taking the infimum over the admissible exponents proves the result.
\end{proof}

In particular, if $K$ is self-similar and satisfies the strong
separation condition, then it is Ahlfors regular and
$\dim_AK=\dim_HK$; see, e.g., \cite{FraserBook}.

For a continuous function $\Phi:K\to[1-\alpha,1]$ and
$\beta\in(1-\alpha,1)$, set
\[
K_{\Phi\geq\beta}=\{y\in K:\Phi(y)\geq\beta\}.
\]

The following theorem is the general prescription result of this
section. It assumes a dimensional property true for all $K_{\Phi\geq\beta}$, which is a way to describe  the distribution of the values of $\Phi$ on $K$.

\begin{theorem}\label{th-cantor-renewal}
Let $0<\alpha<1$, let $K\subset[0,1]$ be a non-empty compact set
with $\dim_A K<1$, and let
$\Phi:K\to[1-\alpha,1]$ be continuous. Suppose that, for every
$\beta\in(1-\alpha,1)$,
\begin{equation}\label{eq-cantor-assouad-stratified}
\dim_A K_{\Phi\geq\beta}\leq \frac{1-\beta}{\alpha}.
\end{equation}
Then there exists $f\in C^\alpha([0,1],[0,1])$ such that
\begin{equation}\label{eq-prescription-on-K}
\mbox{for every }y\in K,\qquad \dim_H L_f(y)=\Phi(y).
\end{equation}
while $L_f(y)$ is finite for every $y\in[0,1]\setminus K$.
In addition, $f(0)=0$ and $f(1)=1$.
\end{theorem}

\begin{remark}
By Theorem~\ref{th-main1}, any $f\in C^\alpha([0,1])$ satisfying
\eqref{eq-prescription-on-K} must satisfy
$\dim_H K_{\Phi\geq\beta}\leq (1-\beta)/\alpha$ for every
$\beta\in(1-\alpha,1)$. Theorem~\ref{th-cantor-renewal} shows that this
necessary condition becomes sufficient when $\dim_H$ is
replaced by $\dim_A$. The Assouad
condition is not necessary in general (for instance, Rajala's function
\cite{Raj26} realizes $\Phi\equiv1-\alpha$ on $K=[0,1]$), obtaining such a necessary condition would be nice. 
\end{remark}

Lemma~\ref{lem-assouad-renewal} gives the uniform renewal estimates
needed below. Indeed, let $s$ be  such that
\begin{equation}\label{eq-cantor-s-exponent}
\dim_A K<s<1.
\end{equation}
For every $\eta>0$ and every $\beta\in(1-\alpha,1)$ with
$K_{\Phi\geq\beta}\neq\emptyset$, choose $d_\beta = d_\beta (\eta)$ satisfying
\begin{equation}\label{eq-cantor-dbeta-exponent}
\dim_A K_{\Phi\geq\beta}<d_\beta
<\min\left\{s,\frac{1-\beta}{\alpha}+\eta\right\}.
\end{equation}
Such exponents exist by monotonicity of the Assouad dimension  and
\eqref{eq-cantor-assouad-stratified}. Consequently there are
constants $C_K>0$ and $C_\beta=C_\beta(\eta)>0$, independent of $m,j,D$, such that
\begin{align}
\#\mathcal C_j^K(D)&\leq C_K2^{js},\label{eq-cantor-urp-K}\\
\#\mathcal C_j^{K_{\Phi\geq\beta}}(D)&\leq C_\beta2^{jd_\beta}.
\label{eq-cantor-urp-beta}
\end{align}
  Theorem~\ref{th-main-cantor} is deduced from Theorem~\ref{th-cantor-renewal} via its
$d$-dimensional version, Corollary~\ref{cor-cantor-high-dimensional}, in
Section~\ref{subsec-high-dim-cantor}.

\subsection{Choice of generations}

For every $D\in\mathcal F_m(K)$, set
\[
\Phi_D^+=\max_{y\in K\cap D}\Phi(y),\qquad
\Phi_-=\min_{y\in K}\Phi(y),\qquad\Phi_+=\max_{y \in K} \Phi(y).
\]
Since $K$  is fixed, we write  $\mathcal F_m=\mathcal F_m(K)$  
and $\mathcal C_j(D)=\mathcal C_j^K(D)$. For  
$\varepsilon>0$ and $D'\in\mathcal F_{m+j}$, let
\begin{equation}
\label{def-Ajd}
A_{j,\varepsilon}(D')=
2^{\frac{j}{\alpha}\max\{1-\alpha,\Phi_{D'}^+-\varepsilon\}}.
\end{equation}
The next lemma ensures that the crossings of the $v$-active descendants of $D$ use at most one quarter of the available horizontal length, leaving enough room
for the affine connections across the vertical gaps.

\begin{lemma}\label{lem-cantor-cost2}
For every $\varepsilon>0$, there exists an integer
$j_0(\varepsilon)\geq1$ such that, for all $m\geq0$,
$j\geq j_0(\varepsilon)$ and $D\in\mathcal F_m$,
\begin{equation}\label{eq-cantor-cost}
\sum_{D'\in\mathcal C_j(D)}
 A_{j,\varepsilon}(D')\,|D'|^{1/\alpha}
\leq \frac14|D|^{1/\alpha}.
\end{equation}
\end{lemma}
\begin{proof}
In this proof, we choose $\eta=\ep/(4\alpha)$. We first estimate the sum with
$2^{j(\Phi_{D'}^+-\varepsilon)/\alpha}$ instead of  
$A_{j,\varepsilon}(D')$.
Choose a finite subdivision
\[
1-\alpha=\beta_0<\beta_1<\cdots<\beta_N=1
\]
such that, for every $1\leq r\leq N$,
\begin{equation}\label{eq-cantor-cost-partition}
\beta_r-\beta_{r-1}<\frac{\varepsilon}{2},
\qquad
\beta_1-(1-\alpha)<\frac{\alpha(1-s)}2.
\end{equation}
For $1\leq r<N$, let
\[
\mathcal C_j^{(r)}(D)
=\{D'\in\mathcal C_j(D):\beta_{r-1}
   \leq\Phi_{D'}^+<\beta_r\},
\]
and for $r=N$ set
\[
\mathcal C_j^{(N)}(D)
=\{D'\in\mathcal C_j(D):\beta_{N-1}
   \leq\Phi_{D'}^+\leq\beta_N\}.
\]
For $r=1$, we use \eqref{eq-cantor-urp-K}, and  for $r\geq2$,
every $D'\in\mathcal C_j^{(r)}(D)$ meets
$K_{\Phi\geq\beta_{r-1}}$, so we can use
\eqref{eq-cantor-urp-beta}. They together give
\[
\#\mathcal C_j^{(1)}(D)\leq C_K2^{js},
\qquad
\#\mathcal C_j^{(r)}(D)
\leq C_{\beta_{r-1}}2^{jd_{\beta_{r-1}}}
\quad(2\leq r\leq N).
\]
If $K_{\Phi\geq\beta_{r-1}}$ is empty, the corresponding family
is empty and its contribution is omitted. For every non-empty
family with $r\geq2$, our choice of $\eta$, together with our assumptions \eqref{eq-cantor-dbeta-exponent} and
\eqref{eq-cantor-cost-partition}, gives
\[
d_{\beta_{r-1}}-\frac{1-\beta_r+\ep}{\alpha}
<\frac{1-\beta_{r-1}}{\alpha}
+\frac{\ep}{4\alpha}
-\frac{1-\beta_r+\ep}{\alpha}
=\frac{\beta_r-\beta_{r-1}-3\ep/4}{\alpha}
<-\frac{\ep}{4\alpha}<0.
\]

For $r=1$, we have instead $ s-\frac{1-\beta_1+\varepsilon}{\alpha}
< -\frac{1-s}{2} <0$. 
Consequently, uniformly in $m$ and $D\in \mathcal{F}_m$, when $j$ tends to infinity,  
\begin{align*}
\sum_{D'\in\mathcal C_j(D)}
 2^{j(\Phi_{D'}^+-\varepsilon)/\alpha}2^{-j/\alpha} \leq C_K2^{-j(1-s)/2}
 +\sum_{r=2}^N C_{\beta_{r-1}}2^{-j\varepsilon/(4\alpha)}
 \longrightarrow0 .
\end{align*}
On the other hand, the URP for $K$ gives
\[
\sum_{D'\in\mathcal C_j(D)}
 2^{j(1-\alpha)/\alpha}2^{-j/\alpha}
=\#\mathcal C_j(D)\,2^{-j}
\leq C_K2^{-j(1-s)}.
\]
Recalling \eqref{def-Ajd}, the last two estimates give that, uniformly in $m$ and $D \in \mathcal{F}_m$,  
\[
\sum_{D'\in\mathcal C_j(D)}
 A_{j,\varepsilon}(D')2^{-j/\alpha}\longrightarrow 0.
\] Since
$|D'|^{1/\alpha}=2^{-j/\alpha}|D|^{1/\alpha}$,
the lemma follows.
\end{proof}

We choose the generations so that Lemma \ref{lem-cantor-cost2} can be applied
with a sequence $\varepsilon_p\downarrow0$, and so that
the variation of $\Phi$ on each $v$-active vertical interval
tends to zero at the same rate. Let $J\geq1$ be fixed later, and put   $m_0=0$, $h_0=\lambda_0=1$, and for $p\geq 1$ 
\begin{equation}\label{eq-cantor-scales}
j_p=J+p,\quad  m_p=\sum_{r=1}^p j_r,
\quad h_p=2^{-m_p},\quad\lambda_p=2^{-m_p/\alpha}.
\end{equation}
 Thus $h_p=\lambda_p^\alpha$ and
\begin{equation}\label{eq-tempered-scales}
\frac{j_p}{m_{p-1}}\longrightarrow0,\qquad
\frac{m_p}{m_{p-1}}\longrightarrow1,\qquad
\frac{p}{m_p}\longrightarrow0
\quad(p\to\infty).
\end{equation}
Write
\[
\omega_p=\max\{|\Phi(y)-\Phi(y')|:
            y,y'\in K,\ |y-y'|\leq h_p\}.
\]
By uniform continuity, one has $\omega_p\to0$.

We now specify $\varepsilon_p$.   First
choose $J$ so large that
\[
j_1\geq j_0(2^{-1} ),\qquad
\omega_1\leq 2^{-1},\qquad
2^{j_1(1-\alpha)/\alpha}\geq4.
\]
We can then choose integers
$1=P_1<P_2<\cdots$ such that for every $k\geq1$,
\[
p\geq P_k\quad\Longrightarrow\quad
j_p\geq j_0(2^{-k}),\qquad\omega_p\leq 2^{-k}.
\]
Set $\varepsilon_p=2^{-k}$ for $P_k\leq p<P_{k+1}$.
It follows that $\varepsilon_p\downarrow0$,
\begin{equation}\label{eq-cantor-oscillation-control}
j_p\geq j_0(\varepsilon_p),\qquad
\mbox{for every }D'\in\mathcal F_{m_p},\quad
\sup_{y,y'\in K\cap D'}|\Phi(y)-\Phi(y')|
\leq\varepsilon_p.
\end{equation}
and $A_{j_p,\varepsilon_p}(D')\geq4$ for every $v$-active
$D'\in\mathcal F_{m_p}$. Define $M_{p,D'}$ to be the
largest odd integer not exceeding $A_{j_p,\varepsilon_p}(D')$ (we need $M_{p,D'}$ to be odd for the construction, see Figure \ref{fig:first-generation-horizontal} and next subsection).
We have
\begin{equation}\label{eq-cantor-odd-estimate}
 A_{j_p,\varepsilon_p}(D')/2
\leq M_{p,D'}\leq A_{j_p,\varepsilon_p}(D').
\end{equation}

Applying Lemma~\ref{lem-cantor-cost2} at every generation, we get
\begin{equation}\label{eq-cantor-active-cost}
\mbox{for every }D\in\mathcal F_{m_{p-1}},\qquad
\sum_{D'\in\mathcal C_{j_p}(D)}M_{p,D'}\lambda_p
\leq \lambda_{p-1} /4.
\end{equation}
Moreover, the use of the maximum in the definition of
$A_{j_p,\varepsilon_p}(D')$ gives
\begin{equation}\label{eq-cantor-block-lower}
M_{p,D'}\lambda_p
\geq\frac12\lambda_{p-1}2^{-j_p}
=\frac12\frac{|D'|}{|D|}\lambda_{p-1}.
\end{equation}
Summing these bounds shows that
\begin{equation}\label{eq-cantor-positive-gaps}
\sum_{D'\in\mathcal C_{j_p}(D)}|D'|
\leq\frac12|D|.
\end{equation}
Thus the total length of the vertical gaps left between
the $v$-active descendants, including the possible gaps at the
ends of $D$, is at least $|D|/2$. In our construction below, the vertical intervals will be the vertical place where our intermediate functions oscillate affinely on a successive intervals.  
The above condition will ensure that one can make the function oscillate enough times to create a level set of desired dimension.  
More precisely, the construction will be  carried out inside active rectangles of the form
$\mathcal R=I\times D$, with $|D|=|I|^\alpha$. At generation $p$,
the $v$-active descendants $D'\in\mathcal C_{j_p}(D)$ will be crossed
$M_{p,D'}$ times on horizontal intervals of length $\lambda_p$.
By \eqref{eq-cantor-active-cost}, these crossings occupy a small part of   $I$, and  the remaining horizontal length is used for
affine connections across the vertical gaps. We now describe the
first two generations before giving the general step, we go a bit faster than in the previous sections since the construction follows a similar process (though with important differences).

\subsection{Function of first generation}

We start from the root rectangle
$\mathcal R_\emptyset=[0,1]\times[0,1]$, with
$I_\emptyset=[0,1]$, orientation $\sigma_\emptyset=1$, and
$\mathcal A_0=\{\emptyset\}$. Recall that
$m_1=j_1$, $h_1=2^{-m_1}$ and
$\lambda_1=2^{-m_1/\alpha}$, so that
$h_1=\lambda_1^\alpha$.

Let $\mathcal F_{m_1}=\{D_1,\ldots,D_{N_1}\}$ be the $v$-active intervals of generation $m_1$, ordered from
bottom to top, and write $D_i=[a_i,b_i]$. For every $i$, let
$M_i=M_{1,D_i}$. By \eqref{eq-cantor-active-cost},
\begin{equation}\label{eq-first-generation-active-length}
\sum_{i=1}^{N_1}M_i\lambda_1\leq1/4.
\end{equation}
Moreover, \eqref{eq-cantor-block-lower} gives
$M_i\lambda_1\geq |D_i|/2$. Hence
$\sum_{i=1}^{N_1}|D_i|\leq1/2$, and the vertical gaps between the
$v$-active intervals have positive total length.

Let us call these gaps $G_0=[0,a_1]$, $G_{N_1}=[b_{N_1},1]$ and
$G_i=[b_i,a_{i+1}]$ for $1\leq i<N_1$. Set
$G_1^{\rm tot}=\sum_{i=0}^{N_1}|G_i|$ and
$\rho_1^{\rm tot}=1-\sum_{i=1}^{N_1}M_i\lambda_1\geq3/4$.

We assign to $G_i$ a horizontal stopping interval $S_i$ of length
$\rho_i=\rho_1^{\rm tot}|G_i|/G_1^{\rm tot}$. 
Starting from $x_0=0$, set
$u_i=x_{i-1}+\rho_{i-1}$,
$S_{i-1}=[x_{i-1},u_i]$, and
$I_{i,k}=[u_i+k\lambda_1,u_i+(k+1)\lambda_1]$
for $0\leq k<M_i$. Finally set
$x_i=u_i+M_i\lambda_1$ and $S_{N_1}=[x_{N_1},1]$.
The intervals $S_i$ are the stopping intervals of the first
generation, see Figure \ref{fig:first-generation-horizontal} for an illustration.

Observe that  
\begin{equation}\label{eq-first-generation-total-length}
\sum_{i=1}^{N_1}M_i\lambda_1+
\sum_{i=0}^{N_1}\rho_i=1.
\end{equation}
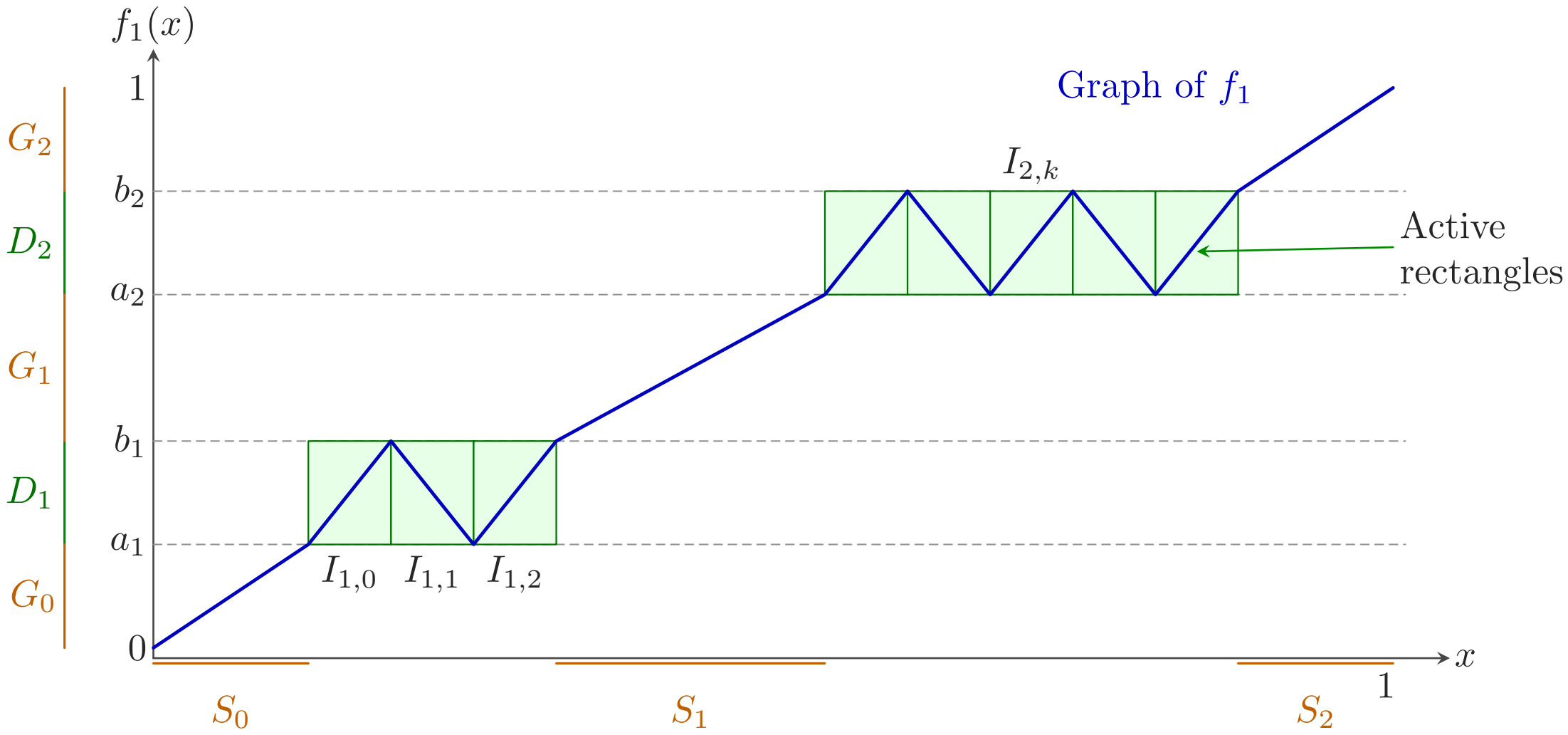
\begin{figure}[ht!]
\centering
\begin{tikzpicture}[ls base,x=0.96cm,y=0.80cm,active/.style={ls active},connecting/.style={ls gap}]
  \draw[ls axis] (0,-0.12)--(12.55,-0.12) node[right] {$x$};
  \draw[ls axis] (0,-0.12)--(0,6.95) node[above] {$f_1(x)$};
  \foreach \v in {1.2,2.4,4.1,5.3} {
    \draw[ls guide] (0,\v)--(12.12,\v);
  }

  \node[anchor=east] at (-0.02,0) {$0$};
  \node[anchor=east] at (-0.02,1.2) {$a_1$};
  \node[anchor=east] at (-0.02,2.4) {$b_1$};
  \node[anchor=east] at (-0.02,4.1) {$a_2$};
  \node[anchor=east] at (-0.02,5.3) {$b_2$};
  \node[anchor=east] at (-0.02,6.5) {$1$};
  \draw[ls active indicator] (-0.86,1.2)--(-0.86,2.4);
  \draw[ls active indicator] (-0.86,4.1)--(-0.86,5.3);
  \draw[ls gap indicator] (-0.86,0)--(-0.86,1.2);
  \draw[ls gap indicator] (-0.86,2.4)--(-0.86,4.1);
  \draw[ls gap indicator] (-0.86,5.3)--(-0.86,6.5);
  \node[anchor=east,ls active label] at (-0.92,1.8) {$D_1$};
  \node[anchor=east,ls active label]  at (-0.92,4.7) {$D_2$};
  \node[anchor=east,ls gap label] at (-0.892,0.6) {$G_0$};
  \node[anchor=east,ls gap label]  at (-0.92,3.25) {$G_1$};
  \node[anchor=east,ls gap label]  at (-0.92,5.9) {$G_2$};
  \foreach \xa in {1.5,2.3,3.1} {
    \draw[active] (\xa,1.2) rectangle ++(0.8,1.2);
  }
  \foreach \xa in {6.5,7.3,8.1,8.9,9.7} {
    \draw[active] (\xa,4.1) rectangle ++(0.8,1.2);
  }
  \draw[ls gap indicator] (0,-0.18) -- (1.5,-0.18);
  \draw[ls gap indicator] (3.9,-0.18) -- (6.5,-0.18);
  \draw[ls gap indicator] (10.5,-0.18) -- (12,-0.18);
  \node[below=2pt,ls gap label] at (0.75,-0.42) {$S_0$};
  \node[below=2pt,ls gap label] at (5.2,-0.42) {$S_1$};
  \node[below=2pt,ls gap label] at (11.25,-0.42) {$S_2$};
  \draw[ls graph]
    (0,0)--(1.5,1.2)--(2.3,2.4)--(3.1,1.2)--(3.9,2.4)
    --(6.5,4.1)--(7.3,5.3)--(8.1,4.1)--(8.9,5.3)
    --(9.7,4.1)--(10.5,5.3)--(12,6.5);
  \node[ls graph label,anchor=west] at (8.7,6.5) {Graph of $f_1$};
  \node[anchor=north] at (1.9,1.12) {$I_{1,0}$};
  \node[anchor=north] at (2.7,1.12) {$I_{1,1}$};
  \node[anchor=north] at (3.5,1.12) {$I_{1,2}$};
  \node[anchor=south] at (8.5,5.33) {$I_{2,k}$};
  \node[anchor=west,align=left] at (12.02,4.6) {Active\\rectangles};
  \draw[ls pointer] (12.0,4.65)--(10.1,4.6);
  \node[below=3pt] at (11.93,-0.11) {$1$};
\end{tikzpicture}
\caption{Illustration of the first generation of the construction. 
On $S_i$, the graph of $f_1$ is an affine connection crossing
the vertical gap $G_i$.  }
\label{fig:first-generation-horizontal}
\end{figure}

On each $S_i$, the function $f_1$ is affine and crosses the
corresponding vertical gap $G_i$. On $I_{i,k}$ it is affine and
crosses $D_i$, upward when $k$ is even and downward when $k$ is odd:
\[
\begin{cases}
f_1(u_i+k\lambda_1)=a_i,\quad
f_1(u_i+(k+1)\lambda_1)=b_i,
&\text{if }k\text{ is even},\\[1mm]
f_1(u_i+k\lambda_1)=b_i,\quad
f_1(u_i+(k+1)\lambda_1)=a_i,
&\text{if }k\text{ is odd}.
\end{cases}
\]
Since $M_i$ is odd, the block associated with $D_i$ starts at
$a_i$ and ends at $b_i$. The successive blocks and stopping
intervals therefore fit continuously, with $f_1(0)=0$ and
$f_1(1)=1$.

For $0\leq k<M_i$, the rectangles
$\mathcal R_{i,k}=I_{i,k}\times D_i$ are the active rectangles
of the first generation, with orientation
$\sigma_{i,k}=(-1)^k$. The stopping intervals are never refined.

\subsection{Function of second generation}

Fix an active rectangle
$\mathcal R=I\times D$ of the first generation, with orientation
$\sigma\in\{-1,1\}$. Its $v$-active descendants are the intervals
$D'\in\mathcal C_{j_2}(D)$. Each $D'$ is crossed
$M_{2,D'}$ times on consecutive horizontal intervals of length
$\lambda_2$. By \eqref{eq-cantor-active-cost}, their total
horizontal length is at most $|I|/4$.

Let $\mathcal G_{j_2}(D)$ be the vertical gaps left between these
descendants, including the possible gaps at the endpoints of $D$.
By \eqref{eq-cantor-positive-gaps}, their total length
$G_2^{\rm tot}(D)$ is at least $|D|/2$. If
$\rho_2^{\rm tot}(D)=|I|-\sum_{D'\in\mathcal C_{j_2}(D)}M_{2,D'}\lambda_2$,
we assign to each gap $G$ a horizontal stopping interval of length
$\rho_{2,D}(G)=\rho_2^{\rm tot}(D)|G|/G_2^{\rm tot}(D)$.

The $v$-active descendants are taken in increasing vertical order
when $\sigma=1$ and in decreasing order when $\sigma=-1$. Inside
the block associated with $D'$, the $M_{2,D'}$ crossings
alternate, the first one having orientation $\sigma$. Since
$M_{2,D'}$ is odd, the block has the same global orientation
$\sigma$ as its parent. Consecutive blocks are joined affinely
through the corresponding stopping intervals. Performing this
construction in every active rectangle of the first generation and
leaving $f_1$ unchanged elsewhere defines a continuous piecewise
affine function $f_2$.

The new active rectangles are
$\mathcal R'=I'\times D'$, with
$|I'|=\lambda_2$ and $|D'|=h_2=\lambda_2^\alpha$.
If $I'$ is the $r$-th crossing in its block, its orientation is
$\sigma'=\sigma(-1)^r$.

\subsection{Function of the $p$-th generation}

Assume that $f_{p-1}$ and the active rectangles of generation
$p-1$ have been constructed. Let
$\mathcal R=I\times D$ be one of them, with orientation $\sigma$.
For every $v$-active descendant
$D'\in\mathcal C_{j_p}(D)$, we take $M_{p,D'}$ consecutive
crossings of $D'$, each on an interval of length $\lambda_p$.
Equation~\eqref{eq-cantor-active-cost} gives
\begin{equation}\label{eq-p-generation-active-length}
\sum_{D'\in\mathcal C_{j_p}(D)}M_{p,D'}\lambda_p
\leq |I|/4.
\end{equation}

Let $\mathcal G_{j_p}(D)$ be the family of vertical gaps and put
$G_p^{\rm tot}(D)=\sum_{G\in\mathcal G_{j_p}(D)}|G|$.
By \eqref{eq-cantor-positive-gaps},
$G_p^{\rm tot}(D)\geq|D|/2$. The remaining horizontal length
$\rho_p^{\rm tot}(D)=|I|-\sum_{D'}M_{p,D'}\lambda_p$ is at least
$3|I|/4$, and the horizontal stopping interval associated with
a gap $G$ has length
\begin{equation}\label{eq-general-gap-length}
\rho_{p,D}(G)=\rho_p^{\rm tot}(D)\frac{|G|}{G_p^{\rm tot}(D)}.
\end{equation}

As at the second generation, the $v$-active descendants are ordered
according to $\sigma$, each block consists of alternating crossings
starting with orientation $\sigma$, and consecutive blocks are
joined affinely through the gaps. We perform this refinement in
every active rectangle and set $f_p=f_{p-1}$ elsewhere. The new
active rectangles $\mathcal R'=I'\times D'$ satisfy
$|I'|=\lambda_p$, $|D'|=h_p=\lambda_p^\alpha$. The $r$-th crossing
in a block has orientation $\sigma'=\sigma(-1)^r$.

\subsection{Convergence and regularity}

\begin{lemma}\label{lem-convergence-cantor}
The sequence $(f_p)_{p\geq1}$ converges uniformly to a function
$f\in C^\alpha([0,1],[0,1])$.
\end{lemma}

\begin{proof}
Let $q>p$. If a point  $x$ does not belong to an active interval of
generation $p$, then $f_q(x)=f_p(x)$. Otherwise, $x$ belongs to an
active interval $I$ associated with an active rectangle $I\times D$ of generation $p$, and all subsequent
refinements remain in this rectangle. Hence
$|f_q(x)-f_p(x)|\leq|D|=h_p$ (recall that all $v$-active intervals at a given generation have same length). Thus
$\|f_q-f_p\|_\infty\leq h_p\to0$, so $(f_p)$ converges uniformly
to a continuous function $f$.

Let us prove a uniform H\"older estimate for $f$. The method is similar to that of the previous sections, i.e. we start by studying the intermediate functions $f_p$ on the blocks on which it is affine, deal with the endpoints, and then pass to the limit - we go faster on the details. Fix an active rectangle
$\mathcal R=I\times D$ of generation $p-1$. If $D'$ is a
$v$-active descendant of $D$, denote by $B(D')$ the horizontal block made
of its $M_{p,D'}$ crossings. From
\eqref{eq-cantor-block-lower},
\begin{equation}\label{eq-holder-block-cost}
|D'|\leq2\frac{|D|}{|I|}\,|B(D')|.
\end{equation}
On each block, $f_p$ is uniformly $\alpha$-H\"older in the sense that  its increments on one subinterval of a block   are bounded by the $\alpha$-th power of the length of this subinterval. More precisely, if
$|u-v|\geq\lambda_p$, then
$|f_p(u)-f_p(v)|\leq|D'|=\lambda_p^\alpha\leq|u-v|^\alpha$;
if $|u-v|<\lambda_p$, the interval $[u,v]$ meets at most two
crossings and
$|f_p(u)-f_p(v)|\leq2^{1-\alpha}|u-v|^\alpha$.

If $G$ is a vertical gap, its horizontal stopping interval has
length $\rho_{p,D}(G)$. Since $\rho_p^{\rm tot}(D)\geq3|I|/4$ and
$G_p^{\rm tot}(D)\leq|D|$, \eqref{eq-general-gap-length} gives
\begin{equation}\label{eq-holder-gap-cost}
|G|\leq\frac43\frac{|D|}{|I|}\rho_{p,D}(G).
\end{equation}
As $|D|=|I|^\alpha$ and $\rho_{p,D}(G)\leq|I|$, the affine
connection across $G$ is also uniformly $\alpha$-H\"older.

If $u<v$ are endpoints of blocks or stopping intervals, summing
\eqref{eq-holder-block-cost} and \eqref{eq-holder-gap-cost}
over the complete pieces contained in $[u,v]$ yields
\[
|f_p(u)-f_p(v)|
\leq2\frac{|D|}{|I|}(v-u)
\leq2|v-u|^\alpha.
\]
For arbitrary $u<v$ in $I$, at most two partial pieces remain at
the ends; the preceding local estimates and the concavity of
$t\mapsto t^\alpha$ therefore give
\begin{equation}\label{uniform-one-step-cantor}
|f_p(u)-f_p(v)|\leq C_*|u-v|^\alpha,
\end{equation}
with $C_*$ depending only on $\alpha$.

Finally, let $x<x'$, put $\eta =x'-x<1$, and choose $p$ so that
$\lambda_p\leq \eta<\lambda_{p-1}$. Then $[x,x']$ meets at most
two active intervals of generation $p-1$. On them we use
\eqref{uniform-one-step-cantor}. Every other piece is contained
in a stopping interval created at some generation $r\leq p-1$;
by \eqref{eq-holder-gap-cost}, its slope is at most
$\frac43\lambda_{r-1}^{\alpha-1}\leq
\frac43 \eta^{\alpha-1}$. Hence
$|f_p(x)-f_p(x')|\leq C'|x-x'|^\alpha$. Since
$\|f-f_p\|_\infty\leq h_p=\lambda_p^\alpha\leq \eta^\alpha$,
\[
|f(x)-f(x')|\leq(C'+2)|x-x'|^\alpha.
\]
Thus $f\in C^\alpha([0,1],[0,1])$.
\end{proof}

\subsection{Dimension of the level sets}
\label{subsec-conclusion}
Let
$\mathcal D$ be the set of dyadic points.
Fix $y\in K\setminus\mathcal D$. There is a unique $v$-active interval $D_p(y)\in\mathcal F_{m_p}$ containing $y$. Set
$M_p(y)=M_{p,D_p(y)}$,
$N_p(y)=\prod_{r=1}^pM_r(y)$, and let
$\mathcal I_p(y)$ be the $N_p(y)$ active horizontal intervals whose
vertical interval contains $y$. Finally,
$K_y=\bigcap_{p\geq1}\bigcup_{I\in\mathcal I_p(y)}I$.

\begin{lemma}\label{lem-cantor-Moran-dimension}
For every $y\in K\setminus\mathcal D$,
\begin{equation}\label{eq-dim-Ky-cantor}
\dim_HK_y=
\lim_{p\to\infty}
\frac{\sum_{r=1}^p\log_2M_r(y)}{m_p/\alpha}
=\Phi(y).
\end{equation}
\end{lemma}
\begin{proof}
By \eqref{eq-cantor-oscillation-control},
$\Phi(y)\leq\Phi_{D_r(y)}^+\leq\Phi(y)+\varepsilon_r$.
Together with \eqref{eq-cantor-odd-estimate}, and recalling \eqref{def-Ajd}, this gives that for every $r\geq 1$, 
\[
\frac{j_r}\alpha
\max\{1-\alpha,\Phi(y)-\varepsilon_r\}-1
\leq\log_2M_r(y)
\leq\frac{j_r}\alpha\max\{1-\alpha,\Phi(y)\}.
\]
Let us recall that  $\Phi(y)\geq1-\alpha$,    $\varepsilon_r\to0$,
$\sum_{r\leq p}j_r=m_p$ and $p/m_p\to0$. All these properties together imply that 
\begin{equation}\label{eq-cantor-count-limit}
\frac{\log_2N_p(y)}{m_p/\alpha}\longrightarrow\Phi(y).
\end{equation}

All intervals in $\mathcal I_p(y)$ have same length $\lambda_p$ and
disjoint interiors. Covering $K_y$ by them and using
\eqref{eq-cantor-count-limit} gives, by the standard box counting argument, 
$\dim_HK_y\leq\Phi(y)$. 

Conversely, consider the probability measure which gives to all intervals of same generation the same mass.  Since the construction process is homogeneous (in the sense that every  interval of generation $p$ gives rise to the same number of sub-intervals of generation $p+1$), the construction of this measure is standard.

For
$\lambda_p\leq r<\lambda_{p-1}$, an interval of length $2r$
meets at most four cylinders of generation $p-1$, hence
$\mu(B(x,r))\leq4/N_{p-1}(y)$. Given $t<\Phi(y)$, the limit
\eqref{eq-cantor-count-limit} and
$m_p/m_{p-1}\to1$ imply, for all large $p$,
$N_{p-1}(y)^{-1}\leq\lambda_p^t\leq r^t$.
The mass distribution principle gives
$\dim_HK_y\geq t$, and we let $t\uparrow\Phi(y)$.
\end{proof}

\begin{lemma}\label{lem-levels-K-nondyadic}
For every $y\in K\setminus\mathcal D$,
$\dim_HL_f(y)=\Phi(y)$.
\end{lemma}
\begin{proof}
Every point of $K_y$ remains in an active rectangle of height
$h_p$ containing $y$ at every generation, hence belongs to
$L_f(y)$. Conversely, a point of $L_f(y)$ which leaves this nested
family must enter a stopping interval. The interior of such an
interval is mapped into a vertical gap disjoint from $K$, and its
endpoints have dyadic values; since $y\notin\mathcal D$, this is
impossible. Thus $L_f(y)=K_y$, up to the countable set of endpoints
of stopping intervals, and Lemma~\ref{lem-cantor-Moran-dimension}
gives the result.
\end{proof}

\begin{lemma}\label{lem-levels-K-dyadic}
For every $y\in K\cap\mathcal D$,
$\dim_HL_f(y)=\Phi(y)$.
\end{lemma}
\begin{proof}
At sufficiently fine generations, $y$ belongs to at most two
adjacent $v$-active vertical intervals, one on each side. Each side
then has a unique continuation, since $y$ remains an endpoint of
all its descendants. Along either continuation,
$\Phi(y)\leq\Phi_{D_p(y)}^+\leq\Phi(y)+\varepsilon_p$, so the
proof of Lemma~\ref{lem-cantor-Moran-dimension} gives dimension
$\Phi(y)$. Every other point of $L_f(y)$ is an endpoint of a
stopping interval created at a finite generation. These points form
a countable set and $\Phi(y)\geq1-\alpha>0$, so they do not affect
the dimension.
\end{proof}

\begin{lemma}\label{lem-levels-outside-K}
For every $y\in[0,1]\setminus K$, the set $L_f(y)$ is finite.
\end{lemma}
\begin{proof}
Set $\delta=\operatorname{dist}(y,K)>0$ and choose $p$ with
$h_p<\delta$. No active vertical interval of generation $p$
contains $y$, since every such interval meets $K$. Hence every
point of $L_f(y)$ has entered a stopping interval during one of the
first $p$ generations. There are only finitely many such intervals,
and $f$ is affine and strictly monotone on each non-degenerate one.
Thus $L_f(y)$ is finite.
\end{proof}

Lemmas~\ref{lem-convergence-cantor},
\ref{lem-levels-K-nondyadic}, \ref{lem-levels-K-dyadic} and
\ref{lem-levels-outside-K} prove Theorem~\ref{th-cantor-renewal}.

\subsection{Higher-dimensional extension}
\label{subsec-high-dim-cantor}

\begin{corollary}\label{cor-cantor-high-dimensional}
Let $d\geq1$, $0<\alpha<1$, let $K\subset[0,1]$ be a non-empty 
compact set with $\dim_A K<1$, and let
$\Phi:K\to[d-\alpha,d]$ be continuous. Suppose that, for every
$\beta\in(d-\alpha,d)$,
\[
\dim_A K_{\Phi\geq\beta}<\frac{d-\beta}{\alpha}.
\]
Then there exists $F\in C^\alpha([0,1]^d,[0,1])$ such that
$$
\dim_H L_F(y)= \begin{cases}
    \Phi(y) & \text{ if } y \in K\\
    d-1 & \text{ if } y \in [0,1]\setminus K.
\end{cases}
$$
\end{corollary}

\begin{proof}
Let us set $\varphi(y) = \Phi(y) - (d-1).$ Then, $\varphi : K \to [1-\alpha, 1]$ is continuous and, for every $\beta\in(1-\alpha,1)$,
$$
\dim_A K_{\varphi \geq \beta} = \dim_A K_{\Phi \geq \beta + (d-1)} < \frac{1-\beta}{\alpha}.
$$
Theorem~\ref{th-cantor-renewal} applies to
$\varphi$ and provides a function $f \in C^\alpha([0,1],[0,1])$. Set
$F(x_1,\ldots,x_d)=f(x_1)$.  Since $f(0)=0$ and
$f(1)=1$, every $L_f(y)$ with $y \in [0,1]$ is non-empty.  The identity
$L_F(y)=L_f(y)\times[0,1]^{d-1}$ and the product formula
$\dim_H(A\times[0,1]^{d-1})=\dim_H A+d-1$
for non-empty $A\subset[0,1]$ give the result.
\end{proof}

We conclude now regarding Theorem  \ref{th-main-cantor}.

\begin{proof}[Proof of Theorem~\ref{th-main-cantor}] 
If $K_{\Phi\geq\beta}\neq\emptyset$, then necessarily $\beta\leq\beta_0$, and
\[
\dim_AK_{\Phi\geq\beta}\leq s\leq\frac{d-\beta}\alpha.
\]
Thus Corollary~\ref{cor-cantor-high-dimensional} applies. Moreover, by its proof,
$L_F(y)=L_f(y)\times[0,1]^{d-1}$ with $L_f(y)$ finite when $y\in[0,1]\setminus K$.
\end{proof}

\section{The continuous case}
\label{sec-continuous}

We now give the proof of Theorem~\ref{th-main-continuous} and Corollary~\ref{cor-main6}. When only continuity is required, the constraints arising from H\"older regularity disappear, and the URP condition is not needed any more. Then,  a variant of the construction of Section~\ref{sec-prescr-1}  makes it possible to prescribe any continuous level set profile, including profiles that reach the endpoint dimensions $0$ and $1$. We first treat the case $d=1$, and generalize it  in Section~\ref{sec-continuous-high-dimension}.

\subsection{Continuous prescription in dimension 1}
Let $\Phi:\zu\to\zu$ be continuous, and for $p\geq1$, set $\Phi_p(y)=\max\{\Phi(y),2^{-p}\}$, and fix $c=1/8$. We start with $f_0(x)=x$ on $[0,1]$.

\medskip
 
{\bf  $\bullet$ Construction:}
The construction is based on an iterative process, similar to those developed in the previous sections.  Since many techniques are analogous, we only provide the main steps.

 So, we start with the initial active rectangle $\mathcal{R}_0=\zu^2$ and the function $f_0(x)=x$. Assume that $f_{p-1}$ is built, affine on a collection of rectangles of generation $p-1$ that are either active or stopping. 
Consider an active rectangle $\mathcal R=I\times J$ of generation $p-1$, where $I$ is an interval included in $ \zu $ and $J\in \mathcal{D}_{p-1}$ is a dyadic interval of generation $p-1$. Write $J=J^0\cup J^1$, where $J^0,J^1\in \mathcal{D}_p$  are the two dyadic subintervals of $J$ (organized in increasing order). Let $z^\nu$ be the midpoint of $J^\nu$, $\nu\in\{0,1\}$, and set
\[
\lambda^\nu=c\,|I|\,2^{-p/\Phi_p(z^\nu)}.
\]
Inside $\mathcal R$, we arrange $2^p$ complete crossings of $J$, alternately increasing and decreasing. Each crossing consists of two active rectangles, with respective vertical intervals $J^0$ and $J^1$ and horizontal lengths $\lambda^0$ and $\lambda^1$, in the order determined by the orientation of the crossing. This is similar  as the construction in Section~\ref{sec-prescr-1}, however, since we no longer require H\"older regularity, the vertical subdivision can simply be chosen to be dyadic. Since $\Phi_p\leq1$,
\[
2^p(\lambda^0+\lambda^1)\leq 2c|I|<\frac12|I|.
\]
Thus the active intervals occupy less than one half of $I$. Since $2^p$ is even, after the last crossing the graph returns to the endpoint of $J$ from which the first crossing started. Also, the vertical intervals of a rectangle of generation $p$ is a dyadic interval in $\mathcal{D}_p$ (but the horizontal intervals are not dyadic). On the remaining horizontal interval we define the function to be affine, joining this point to the other endpoint of the graph in $\mathcal R$. This is the stopping interval associated with $\mathcal R$ and it is never refined later. 
Performing this construction in every active rectangle of generation $p-1$ defines a continuous piecewise affine function $f_p$, with the same values as $f_{p-1}$ at all endpoints of the active intervals of generation $p-1$.

\mk

\begin{figure} 
\begin{tikzpicture}[ls base,x=1cm,y=4cm]





\draw[ls frame] (0,0) rectangle (13.64,1);
\draw[ls guide] (0,0.5)--(13.64,0.5);

\draw[ls dimension] (-1.2,0)--(-1.2,1);
\node at (-1.7,0.50) {$J$};
\node at (-0.5,0.25) {$J_0$};
\node at (-0.5,0.75) {$J_1$};

\draw[ls graph old]
(0,0) -- (13.64,1);

\draw[ls graph]
(0,0)
--(0.72,0.5)
--(1.84,1)
--(2.96,0.5)
--(3.68,0)
--(4.40,0.5)
--(5.52,1)
--(6.64,0.5)
--(7.36,0)
--(8.08,0.5)
--(9.20,1)
--(10.32,0.5)
--(11.04,0)
--(13.64,1);

\foreach \xa/\xb/\lab in {
0/0.72/$\lambda_0$,
0.72/1.84/$\lambda_1$,
1.84/2.96/$\lambda_1$,
2.96/3.68/$\lambda_0$,
3.68/4.40/$\lambda_0$,
4.40/5.52/$\lambda_1$,
5.52/6.64/$\lambda_1$,
6.64/7.36/$\lambda_0$,
7.36/8.08/$\lambda_0$,
8.08/9.20/$\lambda_1$,
9.20/10.32/$\lambda_1$,
10.32/11.04/$\lambda_0$
}{
  \draw[ls tick] (\xa,-0.01)--(\xa,-0.12);
  \node at ({(\xa+\xb)/2},-0.052) {\lab};
}
\draw[ls tick] (11.04,-0.01)--(11.04,-0.12);
\draw[ls tick] (0,-0.09)--(11.04,-0.09);

\draw[ls brace,decoration={brace,mirror,amplitude=4pt}]
(0,-0.16)--(11.04,-0.16)
node[midway,below=4pt]{active part};
\draw[ls brace,decoration={brace,mirror,amplitude=4pt}]
(11.04,-0.16)--(13.64,-0.16)
node[midway,below=4pt]{stopping interval};

\end{tikzpicture}

\medskip

\begin{tikzpicture}[ls base,x=1cm,y=4cm]



\newcommand{\MiniInc}[4]{%
  \pgfmathsetmacro{\xa}{#1}%
  \pgfmathsetmacro{\xb}{#2}%
  \pgfmathsetmacro{\ya}{#3}%
  \pgfmathsetmacro{\yb}{#4}%
  \pgfmathsetmacro{\w}{\xb-\xa}%
  \pgfmathsetmacro{\ym}{(\ya+\yb)/2}%
  \draw[ls graph next]
   (\xa,\ya)
   --({\xa+0.0645652174*\w},\ym)
   --({\xa+0.165*\w},\yb)
   --({\xa+0.2654347826*\w},\ym)
   --({\xa+0.33*\w},\ya)
   --({\xa+0.3945652174*\w},\ym)
   --({\xa+0.495*\w},\yb)
   --({\xa+0.5954347826*\w},\ym)
   --({\xa+0.66*\w},\ya)
   --(\xb,\yb);
}

\newcommand{\MiniDec}[4]{%
  \pgfmathsetmacro{\xa}{#1}%
  \pgfmathsetmacro{\xb}{#2}%
  \pgfmathsetmacro{\yhi}{#3}%
  \pgfmathsetmacro{\ylo}{#4}%
  \pgfmathsetmacro{\w}{\xb-\xa}%
  \pgfmathsetmacro{\ym}{(\yhi+\ylo)/2}%
  \draw[ls graph next]
   (\xa,\yhi)
   --({\xa+0.34*\w},\ylo)
   --({\xa+0.4045652174*\w},\ym)
   --({\xa+0.505*\w},\yhi)
   --({\xa+0.6054347826*\w},\ym)
   --({\xa+0.67*\w},\ylo)
   --({\xa+0.7345652174*\w},\ym)
   --({\xa+0.835*\w},\yhi)
   --({\xa+0.9354347826*\w},\ym)
   --(\xb,\ylo);
}
 
\draw[ls dimension] (-1.2,0)--(-1.2,1);
\node at (-1.7,0.50) {$J$};

\draw[ls frame] (0,0) rectangle (13.64,1);
\draw[ls guide] (0,0.5)--(13.64,0.5);
\draw[ls guide] (0,0.75)--(13.64,0.75);
\draw[ls guide] (0,0.25)--(13.64,0.25);

\node at (-0.5,0.25) {$J_0$};
\node at (-0.5,0.75) {$J_1$};

\foreach \xa/\xb/\yl/\yu in {
0/0.72/0/0.5,
0.72/1.84/0.5/1,
1.84/2.96/0.5/1,
2.96/3.68/0/0.5,
3.68/4.40/0/0.5,
4.40/5.52/0.5/1,
5.52/6.64/0.5/1,
6.64/7.36/0/0.5,
7.36/8.08/0/0.5,
8.08/9.20/0.5/1,
9.20/10.32/0.5/1,
10.32/11.04/0/0.5
}{\draw[ls active outline] (\xa,\yl) rectangle (\xb,\yu);}

\MiniInc{0}{0.72}{0}{0.5}
\MiniInc{0.72}{1.84}{0.5}{1}
\MiniInc{3.68}{4.40}{0}{0.5}
\MiniInc{4.40}{5.52}{0.5}{1}
\MiniInc{7.36}{8.08}{0}{0.5}
\MiniInc{8.08}{9.20}{0.5}{1}

\MiniDec{1.84}{2.96}{1}{0.5}
\MiniDec{2.96}{3.68}{0.5}{0}
\MiniDec{5.52}{6.64}{1}{0.5}
\MiniDec{6.64}{7.36}{0.5}{0}
\MiniDec{9.20}{10.32}{1}{0.5}
\MiniDec{10.32}{11.04}{0.5}{0}

\draw[ls graph next] (11.04,0)--(13.64,1);



\end{tikzpicture}
\caption{Illustration of 2 iterations of the constructive process inside an active rectangle: the curve at step $p-1$ is drawn in gray, at step $p$ in blue, and at step $p+1$ in purple.}
\end{figure}
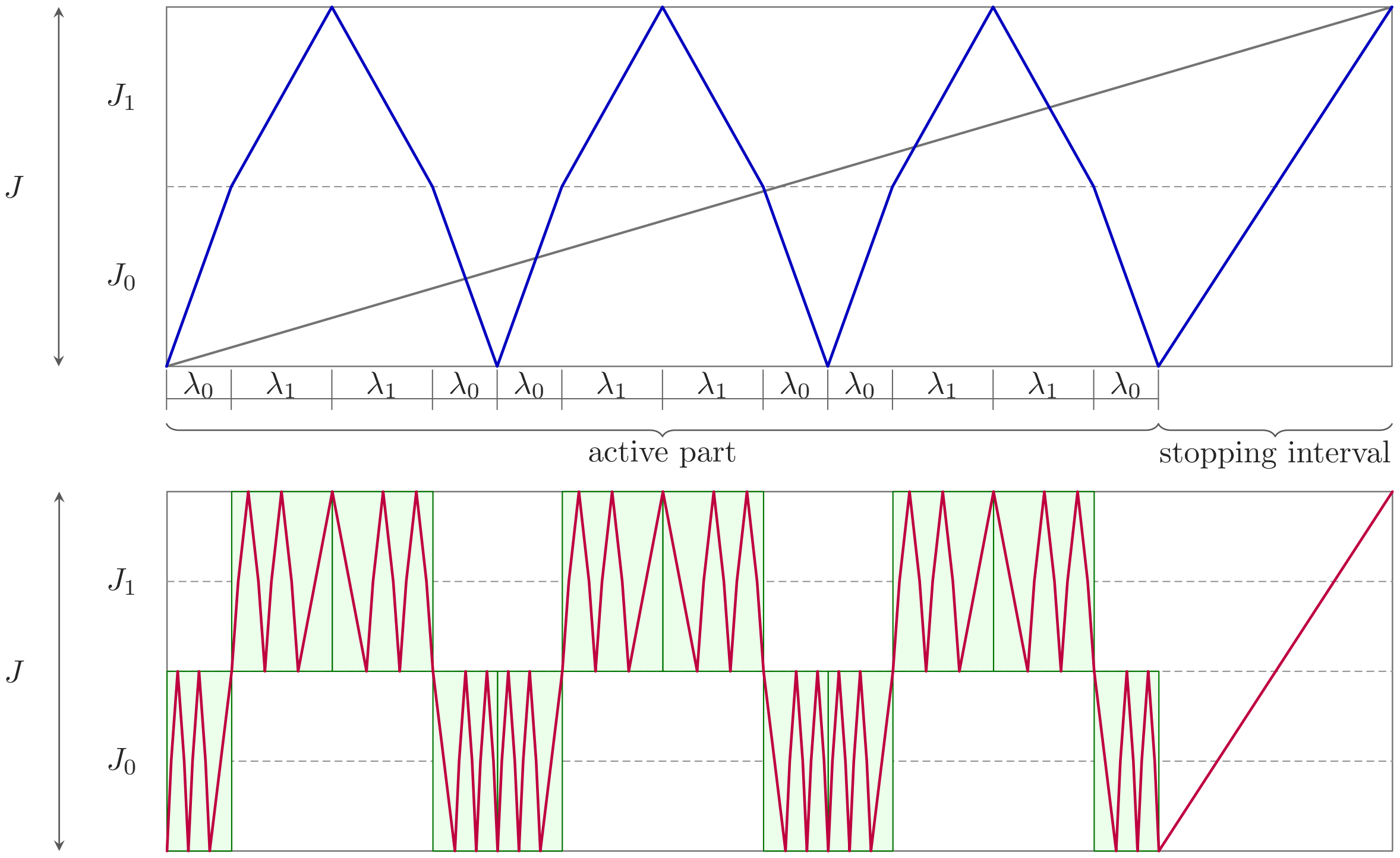 

\medskip
 
{\bf  $\bullet$ Convergence:}
Every active rectangle of generation $p $ has vertical height $2^{-p}$. Therefore, if $q\geq p$ and $x$ still belongs to an active interval of generation $p$, the values $f_p(x)$ and $f_q(x)$ belong to the same vertical interval of length $2^{-p}$; if $x$ has already entered a stopping interval, its value is no longer modified. Hence $\|f_q-f_p\|_\infty\leq2^{-p}$. The sequence $(f_p)$ converges uniformly to a continuous function $f:[0,1]\to[0,1]$. The endpoints are preserved throughout the construction, so $f(0)=0$ and $f(1)=1$.

\medskip
 
{\bf $\bullet$ Dimension of the level sets:} Let $\mathcal D$ be the countable set of endpoints of all dyadic vertical intervals. Fix first $y\notin\mathcal D$. At generation $p$ there is a unique dyadic interval $J_p(y)$ of length $2^{-p}$ containing $y$; let $z_p(y)$ be its midpoint. At the $p$-th refinement, each active interval meeting the level $y$ has exactly $2^p$ active descendants meeting the same level. Put
\[
N_p=\sum_{r=1}^p r=\frac{p(p+1)}2.
\]
Consequently, at generation $p$ there are $2^{N_p}$ such intervals, all of the same length
\begin{equation}\label{eq-c0-Lp}
\Lambda_p(y)=c^p\,2^{-\sum_{r=1}^p r/\Phi_r(z_r(y))}.
\end{equation}
Their interiors are disjoint. Let $\mathcal I_p(y)$ denote this family and set
\[
K_y=\bigcap_{p\geq1}\bigcup_{I\in\mathcal I_p(y)}I.
\]

Since $z_p(y)\to y$ and $2^{-p}\to0$, one has $\Phi_p(z_p(y))\to\Phi(y)$. If $\Phi(y)>0$, weighted Ces\`aro convergence gives
\[
\frac1{N_p}\sum_{r=1}^p\frac{r}{\Phi_r(z_r(y))}\longrightarrow\frac1{\Phi(y)},
\]
since $p/N_p\to0$. Since $c=1/8$, it follows that
\begin{equation}\label{eq-c0-dimquotient}
\frac{\log 2^{N_p}}{-\log \Lambda_p(y)}
=
\frac{N_p}{3p+\displaystyle\sum_{r=1}^p r/\Phi_r(z_r(y))}
\underset{p\to +\infty}{\longrightarrow}\Phi(y).
\end{equation}
If $\Phi(y)=0$, the weighted average in the denominator tends to $+\infty$, and the quotient in~\eqref{eq-c0-dimquotient} tends to $0$.

For completeness, we justify that this quotient gives the Hausdorff dimension although the construction is non-stationary. The upper bound follows directly by covering $K_y$ with the $2^{N_p}$ intervals of length $\Lambda_p(y)$, which gives that $\underline{\dim_B}(K_y)\leq \liminf_{p\to+\infty} \frac{\log 2^{N_p}}{-\log \Lambda_p(y)} = \Phi(y) $. If $\Phi(y)=0$, this already gives $\dim_HK_y=0$. Assume now that $\Phi(y)>0$, and let $0<t<\Phi(y)$. Give each generation-$p$ interval mass $2^{-N_p}$. By~\eqref{eq-c0-dimquotient}, for all sufficiently large $p$,
\begin{equation}\label{eq-c0-first-frostman}
2^{-N_p}\leq \Lambda_p(y)^t.
\end{equation}
  Moreover, by \eqref{eq-c0-dimquotient}, we know that $-\log_2 \Lambda_p(y)\sim N_p/\Phi(y)$ hence 
\[
\frac{-\log_2 \Lambda_p(y)}{-\log_2 \Lambda_{p-1}(y)}
\sim\frac{N_p}{N_{p-1}}\longrightarrow 1.
\]
Hence, using~\eqref{eq-c0-dimquotient},
\[
\frac{-\log\big(2^{N_p}\Lambda_p(y)\big)}{-\log \Lambda_{p-1}(y)}\longrightarrow1-\Phi(y).
\]
Since $t<\Phi(y)$, for all sufficiently large $p$,
\begin{equation}\label{eq-c0-second-frostman}
\big(2^{N_p}\Lambda_p(y)\big)^{-1}\leq \Lambda_{p-1}(y)^{\,t-1}.
\end{equation}
If $\Lambda_p(y)\leq r<\Lambda_{p-1}(y)$, a ball of radius $r$ intersects at most $C(1+r/\Lambda_p(y))$ generation-$p$ intervals. Therefore, using \eqref{eq-c0-first-frostman} and \eqref{eq-c0-second-frostman},
\[
\mu(B(x,r))
\leq C\left(2^{-N_p}+\frac{r}{2^{N_p}\Lambda_p(y)}\right)
\leq C' r^t.
\]
The mass distribution principle yields $\dim_HK_y\geq t$. Letting $t\uparrow\Phi(y)$ and combining with the upper bound gives $\dim_HK_y=\Phi(y)$.

\mk
{\bf $\bullet$ Identification of $K_y$ with $L_f(y)$  up to a countable set:} On every stopping interval, $f$ is affine and strictly monotone, hence each such interval contains at most one point of $L_f(y)$. There are only countably many stopping intervals. If $x\in K_y$, then $x$ belongs to an active interval at each generation, whose associated vertical interval contains $y$. Since the length of these intervals tends to $0$, we have $f(x) = y$.  Conversely, for $y\notin\mathcal D$, a point of $L_f(y)$ which never stops has the unique vertical address defining $K_y$. Thus $L_f(y)$ differs from $K_y$ by at most a countable set, and $\dim_H L_f(y)=\Phi(y)$.

Finally, let $y\in\mathcal D$. As in Lemma~\ref{lem-boundary-levels-prescription}, there are at most two vertical continuations, one on each side of $y$, and no further bifurcation occurs along either continuation. On each non-empty continuation the preceding computation applies, since the associated midpoints still converge to $y$. The remaining points of $L_f(y)$ belong to stopping intervals and form a countable set. Hence for every $y\in[0,1]$, $\dim_HL_f(y)=\Phi(y)$.

\subsection{The higher-dimensional case}
\label{sec-continuous-high-dimension}

Assume that the one-dimensional case has been proved. Let
$\Phi_d:[0,1]\to[d-1,d]$ be continuous and set $\Phi(y)=\Phi_d(y)-(d-1)$, so that
$\Phi:[0,1]\to[0,1]$. By the one-dimensional case, there is a continuous
$g:[0,1]\to[0,1]$ with $g(0)=0$, $g(1)=1$ and $\dim_H L_g(y)=\Phi(y)$ for every
$y\in[0,1]$. Setting $f(x_1,\dots,x_d)=g(x_1)$, we have $f(0,\dots,0)=0$,
$f(1,\dots,1)=1$, and $L_f(y)=L_g(y)\times[0,1]^{d-1}$, where $L_g(y)\neq\emptyset$
since $g(0)=0$ and $g(1)=1$. Therefore
\[
\dim_H L_f(y)=\dim_H L_g(y)+d-1=\Phi_d(y).
\]

\subsection{Prescription of multifractal spectrum}

We end this section by the prescription of a multifractal spectrum. An amusing property is that   it  again relies on two successive prescription results: the   prescription we already used, and the  prescription for H\"older exponents of continuous functions using a wavelet-based method.  

\begin{proof}[Proof of Corollary~\ref{cor-main6}]
Define
\[
\mbox{for every }t\in[0,1],\qquad
\widetilde D(t)=D\big(h_-+(h_+-h_-)t\big).
\]
By Theorem~\ref{th-main-continuous}, there exists a continuous function $u:[0,1]\to[0,1]$, with $u(0)=0$ and $u(1)=1$, such that
\[
\mbox{for every }t\in[0,1],\qquad
\dim_HL_u(t)=\widetilde D(t).
\]
Set $h(x)=h_-+(h_+-h_-)u(x)$. Then $h$ is continuous, has range $[h_-,h_+]$, and
\[
\mbox{for every }H\in[h_-,h_+],\qquad
\dim_H\{x:h(x)=H\}=D(H).
\]
Since $h$ is positive and continuous, the pointwise H\"older exponent prescription theorem of Daoudi, L\'evy V\'ehel and Meyer~\cite{DLM98} provides a continuous function $g$ such that for every $x\in[0,1]$, $H_g(x)=h(x)$. 
Thus $E_g(H)=\{x:H_{g}(x)=H\}=\{x:h(x)=H\}$, which proves the announced formula for $D_g$ and the emptiness of $E_g(H)$ outside $[h_-,h_+]$. 
\end{proof}

\section{Prescription of the level set spectrum}
\label{sec-prescr-S_f}

We now use the previous level set profile prescription results  to prescribe the level-set dimension spectrum itself. We start with the continuous case, where the mechanism of successive prescriptions is particularly simple.

\subsection{Continuous prescription}

\begin{proof}[Proof of Theorem~\ref{th-main-continuous-prescription}]
Apply Theorem~\ref{th-main-continuous} with $d=1$ to $t\mapsto\Psi(d-1+t)$: we obtain a
continuous $G:[0,1]\to[0,1]$ with $\dim_H L_G(t)=\Psi(d-1+t)$ for every $t\in[0,1]$.
The function $g=d-1+G:[0,1]\to[d-1,d]$ is continuous and $\dim_H L_g(\beta)=\Psi(\beta)$
for every $\beta\in[d-1,d]$. Applying Theorem~\ref{th-main-continuous} a second time, now in
dimension $d$ with $\Phi=g$, yields a continuous $f:[0,1]^d\to[0,1]$ satisfying  that for every $y\in[0,1]$, 
$\dim_H L_f(y)=g(y)$. Since $L_f(y)=\emptyset$ for $y\notin[0,1]$,
for every $\beta\in[d-1,d]$,
\[
Y_f(\beta)=\{y\in[0,1]:g(y)=\beta\}=L_g(\beta),
\qquad\text{hence}\qquad S_f(\beta)=\Psi(\beta),
\]
and $Y_f(\beta)=\emptyset$ for $\beta<d-1$ since $g\geq d-1$.
\end{proof}


\subsection{Subcritical prescription}

\begin{proof}[Proof of Theorem~\ref{th-main-spectrum}]
Define the continuous function $\widetilde\Psi(t)=\Psi(a+(b-a)t)$ for every $t \in [0,1]$. By Theorem~\ref{th-main-continuous}, there exists a continuous function $G:[0,1]\to[0,1]$ such that
\[
\mbox{for every }t\in[0,1],\qquad \dim_H L_G(t)=\widetilde\Psi(t).
\] 
Define $F=a+(b-a)G$.  Then $F:[0,1]\to[a,b]$ is continuous, and
\[
\mbox{for every }\beta\in[a,b],\qquad
\dim_H L_F(\beta)=\Psi(\beta).
\]
Since $F([0,1])\subset[a,b]$ and 
$[a,b]\subset(d-1,d-\alpha)$, we can apply Theorem~\ref{th-main3} to obtain
$f\in C^\alpha([0,1]^d,[0,1])$ such that
\[
\mbox{for every }y\in[0,1],\qquad
\dim_H L_f(y)=F(y).
\]
Since $F(y)>0$ for every $y \in [0,1]$, the levels of $f$ are all non-empty,
and for every $\beta\in[a,b]$,
\[
Y_f(\beta)=\{y :F(y)=\beta\}=L_F(\beta).
\]
Hence $\dim_HY_f(\beta)=\Psi(\beta)$, while the
level-set dimensions of $f$ never lie outside $[a,b]$.
\end{proof}

\subsection{Supercritical prescription}

\begin{lemma}\label{lem-cantor-coding-dimension}
Let $0<H<1$, put $r=2^{-1/H}<1/2$, and let $K$ be the attractor
of the similarities $u_0(x)=rx$ and $u_1(x)=1-r+rx$.
Let $p:K\to[0,1]$ be the continuous surjection which maps
an address $(a_n)_{n\geq1}\in\{0,1\}^{\mathbb N}$ to
$\sum_{n\geq1}a_n2^{-n}$.  Then
\[
\dim_H p^{-1}(E)=H\dim_H E
\quad\text{for every }E\subset[0,1].
\]
\end{lemma}
\begin{proof}
At generation $n$, the $2^n$ Cantor cylinders have diameter
$r^n=2^{-n/H}$ and are uniformly separated at this scale.
Their images under $p$ are the dyadic intervals of length $2^{-n}$,
up to the countable set of binary endpoints.  A dyadic cover of
$E$ therefore lifts to a cover of $p^{-1}(E)$ by corresponding
Cantor cylinders, proving
$\dim_H p^{-1}(E)\leq H\dim_H E$.
Conversely, any interval of length comparable to $r^n$ intersects
at most a uniformly bounded number of Cantor cylinders of level
$n$, whose images are dyadic intervals of length $2^{-n}$.
Thus any cover of $p^{-1}(E)$ projects to a cover of
$E=p(p^{-1}(E))$, proving
$\dim_H E\leq H^{-1}\dim_H p^{-1}(E)$.
\end{proof}

\begin{proof}[Proof of Theorem~\ref{th-main-super-spectrum}]
Write $a=d-\alpha$, $b=\beta_0$, and choose
\[
H=\frac{d-\beta_0}{\alpha}\in(0,1).
\]
Let $K,p$ be the homogeneous self-similar Cantor set and
coding map of Lemma~\ref{lem-cantor-coding-dimension}.
In particular $\dim_HK =\dim_A K =H$ and $K$ satisfies the URP with exponent $H$.

Define the continuous function $\Theta :[0,1] \to [0,1]$ by $\Theta(t)=\frac1H\Psi(a+(b-a)t)$. 
By Theorem~\ref{th-main-continuous}, there is a continuous function 
$G : [0,1] \to [0,1]$ such that
\[
\mbox{for every }t\in[0,1],\qquad
\dim_H L_G(t)=\Theta(t).
\]
Define $g(x)=a+(b-a)G(x)$, so that
\[
\mbox{for every }\beta\in[a,b],\qquad
\dim_H L_g(\beta)=\frac{\Psi(\beta)}H.
\]
Set $\varphi=g\circ p:K\to[a,b]$.
Lemma~\ref{lem-cantor-coding-dimension} now gives
\begin{equation}\label{eq-cantor-spectrum-prescribed}
\mbox{for every }\beta\in[a,b],\qquad
\dim_H\{y\in K:\varphi(y)=\beta\}
=H\dim_H L_g(\beta)=\Psi(\beta).
\end{equation}

Since $b=d-\alpha H=d-\alpha\dim_A K$, we have
$\varphi(K)\subset[d-\alpha,d-\alpha\dim_A K]$,
and Theorem~\ref{th-main-cantor} applies to $K$ and $\varphi$.
We obtain $f\in C^\alpha([0,1]^d,[0,1])$ such that
$\dim_HL_f(y)=\varphi(y)$ for $y\in K$, and $\dim_HL_f(y)=d-1$ for $y\in[0,1]\setminus K$.
Since $d-1<a=d-\alpha$, for every $\beta\in[a,b]$, $ Y_f(\beta)=\{y\in K:\varphi(y)=\beta\}$. 
The identity \eqref{eq-cantor-spectrum-prescribed} then proves that
$S_f=\Psi$ on $[a,b]$.

Finally, $L_f(y)=\emptyset$ for $y\notin[0,1]$, $\dim_H L_f(y)\in[a,b]$ for $y\in K$, and
$\dim_H L_f(y)=d-1<a$ for $y\in[0,1]\setminus K$. Hence $Y_f(\beta)=\emptyset$ for
$\beta\notin\{d-1\}\cup[a,b]$, and $Y_f(d-1)=[0,1]\setminus K$, which has full
Lebesgue measure since $\dim_H K=H<1$. Thus $S_f(d-1)=1$.

\end{proof}

\noindent\textbf{Acknowledgments.} This project was partially supported by the Tournesol program, a Partenariat Hubert Curien (PHC). C. Esser acknowledges financial support from the Fonds de la Recherche Scientifique (F.R.S.-FNRS, Belgium) through CFR funding No. J.0067.26, and from the Fonds Thelam, managed by the King Baudouin Foundation (Belgium). 

\bibliographystyle{plain}

\end{document}